\documentclass[a4paper,12pt,reqno]{amsart}
\usepackage{amsfonts}
\usepackage{amsmath}
\usepackage{amssymb}
\usepackage[a4paper]{geometry}
\usepackage{mathrsfs}
\usepackage{csquotes}
\usepackage{enumitem}
\usepackage{dirtytalk}
\usepackage{xcolor}

\usepackage[colorlinks]{hyperref}
\renewcommand\eqref[1]{(\ref{#1})} 

\numberwithin{equation}{section}
\theoremstyle{plain}
\newtheorem{thm}{Theorem}[section]
\newtheorem{prop}[thm]{Proposition}
\newtheorem{cor}[thm]{Corollary}
\newtheorem{lem}[thm]{Lemma}
 
\theoremstyle{definition}

\newtheorem{rem}[thm]{Remark}

\begin{document}
  \title[Weighted $L^2$-Rellich identities with cylindrical singularities]
 {Weighted $L^2$-Rellich identities and sharp
inequalities with cylindrical singularities}

\author[M. Kalaman]{Madina Kalaman}
\address{
  Madina Kalaman:
  \endgraf
  SDU University, Kazakhstan
  \endgraf
  and 
  \endgraf
  Institute of Mathematics and Mathematical Modeling, Kazakhstan
    \endgraf
  {\it E-mail address} {\rm madina.kalaman22@gmail.com}
  }

\author[T. Ozawa]{Tohru Ozawa}
\address{
  Tohru Ozawa:
 \endgraf
    Department of Applied Physics
  \endgraf
    Waseda University, Japan
   \endgraf
  {\it E-mail address} {\rm
txozawa@waseda.jp}
}
  
\author[N. Yessirkegenov]{Nurgissa Yessirkegenov}
\address{
  Nurgissa Yessirkegenov:
  \endgraf
  KIMEP University, Kazakhstan
  \endgraf
  {\it E-mail address} {\rm nurgissa.yessirkegenov@gmail.com}
  }

\thanks{The second author is supported in part by JSPS 24H00024.}

\keywords{Weighted Rellich inequality, cylindrical singularity,
boundary singularity, sharp constant, Rellich identity,
Hardy--Rellich inequality, Bessel pair, homogeneous Lie group,
stratified Lie group}
\subjclass[2020]{26D10, 46E35, 22E30, 35A23}

\begin{abstract}
We establish weighted Rellich identities on
$\mathbb R^n=\mathbb R^k\times\mathbb R^{n-k}$
for weights depending on the distance $r=|x'|_k$
to the cylindrical axis $\{x'=0\}$.
For weights singular both on the axis and on the
boundary $r=R$, we obtain exact remainder
formulae for two Rellich-type inequalities
and prove sharpness of the corresponding constants
in the stated parameter ranges.
Extending \cite[Theorem~3.1(I)]{Sano}, we determine
the exact range of validity of a sharp Rellich
inequality with both singularities.
For $k\geq2$ and $\alpha<k$, we show that
\[
\left(\frac{(k-\alpha)(k+\alpha-4)}{4}\right)^2
\int_{r<R}
\frac{|f|^2}{r^\alpha(1-(r/R)^{k-\alpha})^2}\,dx
\leq
\int_{r<R}r^{4-\alpha}|\Delta_{x'}f|^2\,dx
\]
holds for all $f\in C_0^\infty(\{r<R\})$
if and only if
$\alpha\geq2-\sqrt{(k-1)^2+1}$.
The constant is sharp throughout this range,
showing that the additional boundary singularity
preserves the sharpness threshold of the
corresponding whole-space inequality
\cite[Theorem~4.1]{CM12}. We also derive weighted identities for the radial
part of the Laplacian with arbitrary real power
weights, establish Hardy--Rellich identities
associated with Bessel pairs, and obtain related
results on homogeneous and stratified Lie groups.
\end{abstract}
\maketitle

\section{Introduction}\label{section1.1}

The classical Rellich inequality {\cite{Rellich1956}, \cite{Rellich}} is a higher-order analogue of Hardy's inequality. For $n\geq5$ and $f\in C_0^\infty(\mathbb{R}^n\setminus\{0\})$, it states that
\begin{equation}\label{classical}
\int_{\mathbb{R}^n}|\Delta f(x)|^2\,dx
\geq
\left(\frac{n(n-4)}{4}\right)^2
\int_{\mathbb{R}^n}\frac{|f(x)|^2}{|x|^4}\,dx.
\end{equation}
The constant $\left(\frac{n(n-4)}{4}\right)^2$ is sharp, and equality is not attained by any nonzero admissible function, as shown in \cite{Tertikas}.

Rellich inequalities play an important role in the
study of fourth-order elliptic and parabolic equations
and operators with singular potentials. Numerous extensions have been established, including
weighted inequalities, improved constants and
inequalities with explicit remainder terms, see,
among others,  \cite{GA,2,Bennett,Fanelli22,CazacuFidel2024,Costa2009,Davies1995,Davies98,MSS15, DWR,El,WR,Kombe,Hardy,NY,SS,Sano,AN+,D}.

For $n\geq5$, Machihara,
Ozawa and Wadade \cite[Theorem~1.1]{STH2017} proved the radial Rellich identity
\begin{multline}\label{JMI}
\left(\frac{n(n-4)}{4}\right)^2
\left\|\frac{f}{|x|^2}\right\|_{L^2(\mathbb{R}^n)}^2
+\left\|\Delta_rf+\frac{n(n-4)}{4}\frac{f}{|x|^2}\right\|_{L^2(\mathbb{R}^n)}^2
\\
+\frac{n(n-4)}{2}
\left\|\frac{1}{|x|}\partial_rf+\frac{n-4}{2}\frac{f}{|x|^2}\right\|_{L^2(\mathbb{R}^n)}^2
=\|\Delta_rf\|_{L^2(\mathbb{R}^n)}^2,
\end{multline}
where $\partial_r f:=\frac{x}{|x|}\cdot\nabla f$,
$\Delta_r f:=\partial_r^2 f+\frac{n-1}{|x|}\partial_r f$. Together with \cite[Corollary~1.3]{STH2017}, this gives
\begin{equation}\label{improve_discuss}
\left(\frac{n(n-4)}{4}\right)^2
\left\|\frac{f}{|x|^2}\right\|_{L^2(\mathbb{R}^n)}^2
\leq\|\Delta_rf\|_{L^2(\mathbb{R}^n)}^2
\leq\|\Delta f\|_{L^2(\mathbb{R}^n)}^2.
\end{equation}
Bez, Machihara and Ozawa \cite[Theorem~1]{NST2023} extended this identity to all
dimensions $n\geq2$. Huang and Ye \cite[Theorem~1.1]{Huang_Rellich} established
weighted Hardy--Rellich identities involving powers of the radial
part of the Laplacian for all real power weights.
In particular, their second-order identity
\cite[(1.10)]{Huang_Rellich} yields a weighted Rellich
inequality with the sharp constant for the radial part of
the Euclidean Laplacian. We recover this inequality when
$k=n$ and obtain an alternative decomposition of the
nonnegative remainder terms. We also establish two further
decompositions in which the weighted norm of the radial
part of the Laplacian is separated from the lower-order terms.

Weights that depend only on some of the variables appear
in problems with singularities along a subspace.
For example, Badiale and Tarantello \cite{BT}
proved a Sobolev--Hardy inequality with such a weight
and applied it to an elliptic equation from astrophysics.
For related cylindrical Hardy and Sobolev type
inequalities and identities, we refer to \cite{KY24,RSY26}.
In this paper we consider weights of this type for
second-order operators.
The weights are singular on a subspace of
codimension $k$, which we call the cylindrical axis,
and the radial variable is the distance to this subspace.
For $k=n$ we obtain the usual radial case. 

In the cylindrical setting, the operators act only in the $x'$-variables.
We state the identities with unrestricted power weights for functions supported
away from the axis $\{x'=0\}$. This ensures that all weighted integrals are
finite. Under suitable parameter conditions, the inequalities also hold for
functions that do not vanish on the axis. We use this observation in the
Bessel-pair example and in Corollary~\ref{cor:unified}. The extension is
justified by a cutoff argument in the proof of that corollary.

Our main results concern weights singular both on the axis and on the
boundary of a cylinder. Theorem~\ref{Unified Rellich identity} gives
two explicit remainder formulae. Corollary~\ref{cor:unified}
proves sharpness in part~\textup{(i)} when $c=k-\alpha$ and
throughout the range of part~\textup{(ii)}.
For $c=k-\alpha$, Corollary~\ref{cor:full-sharp-range} gives
the exact range in which the first estimate holds with the same
constant for the full Laplacian in the $x'$-variables. In Section~\ref{sec:stratified} we obtain horizontal analogues
by integration by parts with respect to the left-invariant vector fields.

Throughout the paper, for $x=(x',x'')\in\mathbb{R}^k\times\mathbb{R}^{n-k}$ we denote
by $|x'|_k$ the Euclidean norm of $x'$ in $\mathbb{R}^k$, by
$\nabla_k=(\partial_{x_1},\dots,\partial_{x_k})$ the gradient in the $x'$-variables,
and set $r'=|x'|_k$. We write
\[
\partial_{r'}f=\frac{x'}{|x'|_k}\cdot\nabla_k f
\qquad\text{and}\qquad
\Delta_{r,k}f=\partial_{r'}^2 f+\frac{k-1}{|x'|_k}\,\partial_{r'} f
\]
for the radial derivative of $f$ and the radial part of $\Delta_{x'}f$ with respect
to $x'$, respectively. For $k=n$ these are $\partial_r f$ and $\Delta_r f$.

We begin with the following weighted cylindrical
Rellich identity.

\begin{thm} \label{Th3.1}
Let $x=(x',x'') \in \mathbb{R}^k \times \mathbb{R}^{n-k}$ with {$1 \leq k \leq n$, and let $\alpha\in\mathbb{R}$}. Then the following Rellich identity holds for all complex-valued functions $f \in C_0^{\infty}(\mathbb{R}^n \setminus \{x'=0\})$:
\begin{equation}
\begin{aligned}\label{3.1}
\left(\frac{k(k-\alpha)}{4}\right)^2
\left\|\frac{f}{|x'|_k^{\frac{\alpha}{2}}}\right\|_{L^2(\mathbb{R}^n)}^{2}
&=\left\|\frac{\Delta_{r,k}f}{|x'|_{k}^{\frac
{\alpha-4}{2}}}\right\|_{L^{2}(\mathbb{R}^n)}^{2}
-
\frac{(\alpha-4)(2k+\alpha-4)}{4}
\left\|\frac{\partial_{r'} f}{|x'|_k^{\frac{\alpha-2}{2}}}\right\|_{L^2(\mathbb{R}^n)}^{2}
\\
&-
\left\|
\frac{\Delta_{r,k}f}{|x'|_k^{\frac{\alpha-4}{2}}}
-
\frac{\alpha-4}{2}
\frac{\partial_{r'} f}{|x'|_k^{\frac{\alpha-2}{2}}}
+
\frac{k(k-\alpha)}{4}
\frac{f}{|x'|_k^{\frac{\alpha}{2}}}
\right\|_{L^2(\mathbb{R}^n)}^{2}
\\
&-
\frac{k(k-\alpha)}{2}
\left\|
\frac{\partial_{r'} f}{|x'|_k^{\frac{\alpha-2}{2}}}
+
\frac{k-\alpha}{2}
\frac{f}{|x'|_k^{\frac{\alpha}{2}}}
\right\|_{L^2(\mathbb{R}^n)}^{2}.
\end{aligned}
\end{equation}
\end{thm}

If $k\geq\alpha\geq4$, then all terms after the first norm on
the right-hand side are nonpositive. Hence
\[
\left(\frac{k(k-\alpha)}{4}\right)^2
\left\|\frac{f}{|x'|_k^{\frac{\alpha}{2}}}\right\|_{L^2(\mathbb{R}^n)}^2
\leq
\left\|\frac{\Delta_{r,k}f}{|x'|_k^{\frac{\alpha-4}{2}}}\right\|_{L^2(\mathbb{R}^n)}^2.
\]
For $4<\alpha<k$, this constant is strictly smaller than the sharp
constant given in Corollary~\ref{cor:improved} below.
\begin{rem}
For $k=n$ and $\alpha=4$, identity \eqref{3.1} reduces to \eqref{JMI}, that is, to \cite[Theorem~1.1]{STH2017}, which was extended to all $n\geq2$ in \cite[Theorem~1]{NST2023}. For $\alpha=4$ and $k>4$, the inequality above becomes
\[
\left(\frac{k(k-4)}{4}\right)^2
\left\|\frac{f}{|x'|_k^2}\right\|_{L^2(\mathbb{R}^n)}^2
\leq
\|\Delta_{r,k}f\|_{L^2(\mathbb{R}^n)}^2.
\]
In particular, when $k=n$, this is the radial refinement in \eqref{improve_discuss}.

Identity \eqref{3.1} holds for every $\alpha\in\mathbb R$.
The condition $4\leq\alpha\leq k$ used above is sufficient for
all three remainder terms on its right-hand side to be nonpositive.
\end{rem}

\begin{cor}\label{cor:improved}
Let $x=(x',x'')\in\mathbb R^k\times\mathbb R^{n-k}$ with $1\le k\le n$, and let
$\alpha\in\mathbb R$. Then for all complex-valued
$f\in C_0^\infty(\mathbb R^n\setminus\{x'=0\})$,
\begin{equation}\label{improved-id}
\begin{aligned}
&\left\|\frac{\Delta_{r,k}f}{|x'|_k^{\frac{\alpha-4}{2}}}\right\|_{L^2(\mathbb R^n)}^2
=\left(\frac{(k+\alpha-4)(k-\alpha)}{4}\right)^2
\left\|\frac{f}{|x'|_k^{\frac{\alpha}{2}}}\right\|_{L^2(\mathbb R^n)}^2
\\
&+\left(\frac{k+\alpha-4}{2}\right)^2
\left\|\frac{\partial_{r'}f}{|x'|_k^{\frac{\alpha-2}{2}}}
+\frac{k-\alpha}{2}\frac{f}{|x'|_k^{\frac{\alpha}{2}}}\right\|_{L^2(\mathbb R^n)}^2+\left\|\frac{\Delta_{r,k}f}{|x'|_k^{\frac{\alpha-4}{2}}}
-\frac{k+\alpha-4}{2}\frac{\partial_{r'}f}{|x'|_k^{\frac{\alpha-2}{2}}}\right\|_{L^2(\mathbb R^n)}^2 .
\end{aligned}
\end{equation}
In particular, for every $\alpha\in\mathbb R$,
\begin{equation}\label{improved-ineq}
\left(\frac{(k+\alpha-4)(k-\alpha)}{4}\right)^2
\left\|\frac{f}{|x'|_k^{\frac{\alpha}{2}}}\right\|_{L^2(\mathbb R^n)}^2
\le
\left\|\frac{\Delta_{r,k}f}{|x'|_k^{\frac{\alpha-4}{2}}}\right\|_{L^2(\mathbb R^n)}^2,
\end{equation}
and the constant in \eqref{improved-ineq} is sharp.
\end{cor}
\begin{rem}\label{rem:sharp}
For $\alpha\geq4$, the factor $(k+\alpha-4)^2$ is at least $k^2$.
Thus the constant in \eqref{improved-ineq} is at least
$\bigl(k(k-\alpha)/4\bigr)^2$, with equality exactly when
$\alpha=4$ or $\alpha=k$.

For $k=n$ and $4\leq\alpha\leq n$, setting $\lambda=\alpha-4$
in \cite[Example~2.1]{Nguyen2019} gives \eqref{improved-id},
including both remainder terms. Here \eqref{improved-id} holds for
every $\alpha\in\mathbb R$ and every cylindrical dimension
$1\leq k\leq n$.

\end{rem}

If $k<\alpha$, the last squared norm in \eqref{3.1} has the positive
coefficient $-k(k-\alpha)/2$. The following decomposition gives
nonpositive remainder terms when $k<\alpha$ and $\alpha\geq4$.
The identity itself holds for every $\alpha\neq0$.

\begin{thm} \label{Th3.2}
Let $x=(x',x'') \in \mathbb{R}^k \times \mathbb{R}^{n-k}$ with {$1 \leq k \leq n$, and let $\alpha\in\mathbb{R}\setminus\{0\}$}. Then the following Rellich identity holds for all complex-valued functions $f \in C_0^{\infty}(\mathbb{R}^n \setminus \{x'=0\})$:
\begin{multline}\label{th3.2}
\left(\frac{k(k-\alpha)}{4}\right)^2\left\|\frac{f}{\left|x^{\prime}\right|_k^{\frac{\alpha}{2}}}\right\|_{L^2(\mathbb{R}^n)}^2= \left\| \frac{\Delta_{r,k}f}{\left|x^{\prime}\right|_k^{\frac{\alpha-4}{2}}} \right\|_{L^2(\mathbb{R}^n)}^2 
 -\frac{(\alpha-4)(2 k+\alpha-4)}{4}\left\|\frac{\partial_{r'} f}{\left|x^{\prime}\right|_k^{\frac{\alpha-2}{2}}}\right\|_{L^2(\mathbb{R}^n)}^2 \\
 -\left(1+\frac{2 k(k-\alpha)}{\alpha^2}\right) \left\| \frac{\Delta_{r,k}f}{\left|x^{\prime}\right|_k^{\frac{\alpha-4}{2}}} 
 -\frac{\alpha-4}{2} \frac{\partial_{r'} f}{\left|x^{\prime}\right|_k^{\frac{\alpha-2}{2}}}+\frac{k(k-\alpha)}{4} \frac{f}{\left|x^{\prime}\right|_k^{\frac{\alpha}{2}}} \right\|_{L^2(\mathbb{R}^n)}^2 \\
 +\frac{2 k(k-\alpha)}{\alpha^2} \left\| \frac{\Delta_{r,k}f}{\left|x^{\prime}\right|_k^{\frac{\alpha-4}{2}}} 
 -(\alpha-2) \frac{\partial_{r'} f}{\left|x^{\prime}\right|_k^{\frac{\alpha-2}{2}}}+\frac{(k-\alpha)^2}{4} \frac{f}{\left|x^{\prime}\right|_k^{\frac{\alpha}{2}}} \right\|_{L^2(\mathbb{R}^n)}^2,
\end{multline}
\end{thm}

\begin{rem}
Under the assumptions of Theorem~\ref{Th3.2}, suppose that \(k<\alpha\) and \(\alpha\ge4\). Since \(1+\frac{2k(k-\alpha)}{\alpha^2}>0\), all three terms following the first norm on the right-hand side of \eqref{th3.2} are nonpositive. Consequently,
\[
\left(\frac{k(k-\alpha)}{4}\right)^2
\left\|\frac{f}{|x'|_k^{\frac{\alpha}{2}}}\right\|_{L^2(\mathbb{R}^n)}^2
\leq
\left\|\frac{\Delta_{r,k}f}{|x'|_k^{\frac{\alpha-4}{2}}}\right\|_{L^2(\mathbb{R}^n)}^2.
\]
For \(\alpha=4\), this recovers the cylindrical radial Rellich inequality. When \(k=n\geq2\) and \(\alpha=4\), identity \eqref{th3.2}
is equivalent to \cite[(1.5)]{NST2023}. As in the case of Theorem~\ref{Th3.1}, for $\alpha>4$ the constant is smaller
than the sharp constant in \eqref{improved-ineq}.
\end{rem}

Next, we take into account the angular part of $\Delta_{x'}$. The following
identity separates the radial and the tangential parts.
\begin{thm}\label{Th3.3}
Let $x=(x',x'') \in \mathbb{R}^k \times \mathbb{R}^{n-k}$ with $2 \leq k \leq n$, and let $\alpha\in\mathbb{R}$. Then the following Rellich identity holds for all complex-valued functions $f \in C_0^{\infty}(\mathbb{R}^n \setminus \{x'=0\})$:
\begin{equation}
\begin{aligned}\label{thm}
&\left\| \frac{\Delta_{x'}f}{|x'|_{k}^\alpha} \right\|_{L^2\left(\mathbb{R}^n\right)}^2=\left\|\frac{\Delta_{r,k}f}{|x'|^{\alpha}_{k}}\right\|_{L^2\left(\mathbb{R}^n\right)}^2+\left\|\sum_{j=1}^k \frac{1}{|x'|_{k}^{\alpha}}L_j^2 f\right\|_{L^2\left(\mathbb{R}^n\right)}^2
\\&+\frac{(k-2)^2-4(\alpha+1)^2}{2} \sum_{j=1}^k\left\|\frac{1}{|x'|_{k}^{\alpha+1}} L_j f\right\|_{L^2\left(\mathbb{R}^n\right)}^2+2\left\langle-\sum_{j=1}^kL_j^2f_*,f_*\right\rangle,
\end{aligned}
\end{equation}
where $\langle \cdot, \cdot \rangle$ denotes the Hermitian inner product in $L^{2}(\mathbb{R}^{n})$, {$L_j=\partial'_j-\frac{x'_{j}}{|x'|_{k}}\partial_{r'}$} for each $j=1, \ldots, k$, {$f_*=\frac{1}{|x'|^{\alpha}_{k}}\left({\partial_{r'} f}+\left(\frac{k-4}{2}-\alpha\right)\frac{f}{|x'|_{k}}\right)$}, $\Delta_{x^{\prime}}=\sum_{j=1}^k \frac{\partial^2}{\partial\left(x_j^{\prime}\right)^2}$ and $\partial_j^{\prime}=\frac{\partial}{\partial x_j^{\prime}}$.
\end{thm}

The last term in \eqref{thm} is nonnegative. Indeed, for fixed $r=|x'|_k$ and $x''$, the operators $L_j$ are tangential to $\mathbb S^{k-1}$. Therefore, integration by parts on the sphere, which has no boundary, followed by Fubini's theorem in $r$ and $x''$, gives
\[
\left\langle-\sum_{j=1}^kL_j^2f_*,f_*\right\rangle
=\sum_{j=1}^k\|L_jf_*\|_{L^2(\mathbb{R}^n)}^2\geq0.
\]
For the other two angular terms we use the expansion in spherical harmonics on $\mathbb{S}^{k-1}$.

\begin{prop}\label{spec}
Let $2\leq k\leq n$, $\alpha\in\mathbb R$ and
$f\in C_0^\infty(\mathbb R^n\setminus\{x'=0\})$.
For fixed $r=|x'|_k$ and $x''$, write
$f=\sum_{m=0}^{\infty}P_mf$ for its spherical harmonic
decomposition in $\omega=x'/r$.
Then
\begin{align}
\left\|
\sum_{j=1}^k
\frac1{|x'|_k^\alpha}L_j^2f
\right\|_{L^2(\mathbb{R}^n)}^2
=
\sum_{m=1}^\infty
\mu_m^2
\left\|
\frac{P_mf}{|x'|_k^{\alpha+2}}
\right\|_{L^2(\mathbb{R}^n)}^2,
\end{align}
and
\begin{align}
\sum_{j=1}^k
\left\|
\frac{L_jf}{|x'|_k^{\alpha+1}}
\right\|_{L^2(\mathbb{R}^n)}^2
=
\sum_{m=1}^\infty
\mu_m
\left\|
\frac{P_mf}{|x'|_k^{\alpha+2}}
\right\|_{L^2(\mathbb{R}^n)}^2,
\end{align}
where $P_m$ denotes the orthogonal projection onto the spherical harmonics of degree $m$ in the $\omega$-variable and
\[
\mu_m=m(m+k-2).
\]
\end{prop}

Proposition~\ref{spec} and \eqref{thm} give a simple condition under which the
sum of the three angular terms is nonnegative.

\begin{cor}\label{cor} Under the assumptions of Theorem~\ref{Th3.3} (in particular, $k\geq2$), suppose additionally that $(k-1)^2+1\ge 4(\alpha+1)^2$.
Then the sum of the three angular remainder terms in \eqref{thm} is nonnegative. Consequently,
\begin{align}\label{rem}
\left\| \frac{\Delta_{x'}f}{|x'|_{k}^\alpha} \right\|_{L^2(\mathbb{R}^n)}^2
\ge
\left\|
\frac{\Delta_{r,k}f}{|x'|_{k}^{\alpha}}
\right\|_{L^2(\mathbb{R}^n)}^2
\end{align}
holds for all $f\in C_0^\infty(\mathbb R^n\setminus\{x'=0\})$. The constant $1$ in \eqref{rem} is optimal, since
equality holds for every function radial in the
$x'$-variables.
\end{cor}

\begin{rem}
    When $k=n$, Theorem \ref{Th3.3} and Corollary \ref{cor} recover, after setting $\beta=2\alpha$, the weighted full-versus-radial Laplacian identity and comparison in \cite[(1.8), Section 5.1]{Huang_Rellich}. In particular, our condition $(n-1)^{2}+1\geq4(\alpha+1)^{2}$ is equivalent to $|\beta+2|\leq \sqrt{n^2-2n+2}$ in \cite{Huang_Rellich}. For $k<n$, the result gives its cylindrical analogue, with $k$ replacing the Euclidean dimension in the angular decomposition. 
\end{rem}
We also obtain Hardy--Rellich identities for general weights. The Bessel-pair approach to weighted Hardy and
Hardy--Rellich inequalities was developed in
\cite{GhoussoubMoradi1,Lam18,RS25}. Nguyen, Lam-Hoang and Nguyen \cite[Theorem~1.3]{Nguyen2019}
established a Hardy--Rellich identity for the radial differential
operators on homogeneous groups. We prove its cylindrical analogue
for functions with arbitrary angular dependence in $x'$.

For positive functions $A,B\in C^1(0,R)$, we say that $(A,B)$ is a \emph{one-dimensional Bessel pair} on $(0,R)$ if the ordinary differential equation
\[
y''(r)+\frac{A'(r)}{A(r)}y'(r)+\frac{B(r)}{A(r)}y(r)=0
\]
admits a positive solution on $(0,R)$. In particular, for $A(r)=r^{d-1}V(r)$ and $B(r)=r^{d-1}W(r)$, this equation becomes
\[
y''(r)+\left(\frac{d-1}{r}+\frac{V'(r)}{V(r)}\right)y'(r)
+\frac{W(r)}{V(r)}y(r)=0.
\]
We use this definition in the cylindrical and horizontal stratified settings below.

For $R>0$, set
\[
B'(0,R):=\{(x',x'')\in\mathbb{R}^k\times\mathbb{R}^{n-k}:|x'|_k<R\}.
\]

\begin{thm}\label{thm:cyl_rellich}
Let $0<R \leq \infty$, and let $V, W$ be positive $C^1$ functions on $(0,R)$, and assume that \((r^{k-1} V, r^{k-1} W)\) is a one-dimensional Bessel pair on \((0,R)\). Let $\varphi_{V,W,R}$ be a positive solution of
\begin{equation}\label{bessel-ode}
y''(r) + \left( \frac{k-1}{r} + \frac{V'(r)}{V(r)} \right) y'(r) + \frac{W(r)}{V(r)} y(r) = 0, \quad 0<r<R 
\end{equation}
on \((0,R)\). 
Then, for every $f \in C_0^\infty(B'(0,R)\setminus\{x'=0\})$, we have
\begin{equation*}
\begin{split}
&\int_{B'(0,R)} 
V(|x'|_k)\left|\Delta_{r,k}f
\right|^2 dx =
\int_{B'(0,R)}
W(|x'|_k)\left|\partial_{r'}f\right|^2 dx  \\
&+
(k-1)\int_{B'(0,R)}
\left[
\frac{V(|x'|_k)}{|x'|_k^2}
-\frac{V'(|x'|_k)}{|x'|_k}
\right]
\left|\partial_{r'}f\right|^2 dx  \\
&+
\int_{B'(0,R)}
V(|x'|_k)
\varphi_{V,W,R}^2
\left|
\partial_{r'}
\left(
\frac{\partial_{r'}f}{\varphi_{V,W,R}}
\right)
\right|^2
dx,
\end{split}
\end{equation*}
\end{thm}

For $k=n$, the identity in Theorem~\ref{thm:cyl_rellich} agrees
with the Euclidean specialization of \cite[Theorem~1.3]{Nguyen2019}. For $1\leq k<n$, the singularity lies only on the
axis $\{x'=0\}$, and the cylindrical dimension $k$ appears in the Bessel equation.
{The integrability conditions on $V$ near $0$ imposed in \cite{Nguyen2019}, such as
$\int_0^R\frac{dr}{r^{k-1}V(r)}=\infty$, are not
needed for the identity itself, since $f$ has compact support in
$B'(0,R)\setminus\{x'=0\}$.}

The last integral in Theorem~\ref{thm:cyl_rellich} is nonnegative. Hence we obtain
weighted Hardy--Rellich inequalities whenever the first two terms on the
right-hand side can be estimated from below. For example, let $0<R<\infty$, $\lambda\in\mathbb R$,
and let $z_0$ be the first positive zero of the
Bessel function $J_0$. For
\[
V(r)=r^{-\lambda},
\qquad
W(r)=\frac{(k-\lambda-2)^2}{4}\,r^{-\lambda-2}+\frac{z_0^2}{R^2}\,r^{-\lambda},
\]
the corresponding positive solution of \eqref{bessel-ode} is
\[
\varphi_{V,W,R}(r)=r^{-\frac{k-\lambda-2}{2}}\,J_0\!\left(\frac{z_0}{R}\,r\right),
\qquad 0<r<R.
\]
Since
\[
W(r)+(k-1)\left(\frac{V(r)}{r^2}-\frac{V'(r)}{r}\right)
=\frac{(k+\lambda)^2}{4}\,r^{-\lambda-2}+\frac{z_0^2}{R^2}\,r^{-\lambda},
\]
Theorem~\ref{thm:cyl_rellich} gives
\[
\int_{B'(0,R)}\frac{|\Delta_{r,k}f|^2}{|x'|_k^{\lambda}}\,dx
\geq\frac{(k+\lambda)^2}{4}\int_{B'(0,R)}\frac{|\partial_{r'}f|^2}{|x'|_k^{\lambda+2}}\,dx
+\frac{z_0^2}{R^2}\int_{B'(0,R)}\frac{|\partial_{r'}f|^2}{|x'|_k^{\lambda}}\,dx .
\]
Applying the first-order cylindrical ground-state identity
\cite[Theorem~1.1]{DP21} to $f$, with the same $V$, $W$ and
$\varphi_{V,W,R}$, gives
\begin{equation}\label{hardy-bessel}
\int_{B'(0,R)}\frac{|\partial_{r'}f|^2}{|x'|_k^{\lambda}}\,dx
\geq\frac{(k-\lambda-2)^2}{4}\int_{B'(0,R)}\frac{|f|^2}{|x'|_k^{\lambda+2}}\,dx
+\frac{z_0^2}{R^2}\int_{B'(0,R)}\frac{|f|^2}{|x'|_k^{\lambda}}\,dx .
\end{equation}
Applying \eqref{hardy-bessel} with parameter
$\lambda$ to the second integral and with
parameter $\lambda+2$ to the first one, we
obtain, for every
$f\in C_0^\infty(B'(0,R)\setminus\{x'=0\})$,
the improved cylindrical Rellich inequality
\begin{align*}
\int_{B'(0,R)}\frac{|\Delta_{r,k}f|^2}{|x'|_k^{\lambda}}\,dx
&\geq\frac{(k+\lambda)^2(k-\lambda-4)^2}{16}
\int_{B'(0,R)}\frac{|f|^2}{|x'|_k^{\lambda+4}}\,dx\\
&\quad+\frac{z_0^2}{4R^2}\big((k+\lambda)^2+(k-\lambda-2)^2\big)
\int_{B'(0,R)}\frac{|f|^2}{|x'|_k^{\lambda+2}}\,dx\\
&\quad+\frac{z_0^4}{R^4}\int_{B'(0,R)}\frac{|f|^2}{|x'|_k^{\lambda}}\,dx.
\end{align*}

For $k=n$, all three coefficients agree with those in
\cite[Example~2.2, (2.4)]{Nguyen2019}. The leading constant is
sharp for every $\lambda\in\mathbb R$. Indeed, in the sharpness
proof of Corollary~\ref{cor:improved}, take $\alpha=\lambda+4$
and $0\ne\chi\in C_0^\infty((-2,-1))$. Then $r\leq e^{-L}$
on the support of $f_L$, so the two lower-order weighted integrals
are at most $e^{-2L}$ and $e^{-4L}$ times the leading weighted
integral, respectively.

If $\lambda<k-4$, the inequality also holds for all
$f\in C_0^\infty(B'(0,R))$. This follows from the
cutoff argument in the proof of Corollary~\ref{cor:unified}
with $\alpha=\lambda+4$.

Finally, we consider weights that are singular both on the axis
$\{x'=0\}$ and on the boundary of a cylinder. Let $\Omega\subset\mathbb{R}^{n}$
be a bounded convex domain, and let $d(x)=\operatorname{dist}(x,\partial\Omega)$.
The case $m=2$ of Owen's polyharmonic inequality on convex domains
\cite{Owen1999} gives
\begin{equation}\label{owen-rellich}
\int_\Omega|\Delta u|^2\,dx
\geq\frac{9}{16}\int_\Omega\frac{|u|^2}{d(x)^4}\,dx,
\qquad u\in C_0^\infty(\Omega).
\end{equation}

In \cite[Theorem~3.1]{Sano}, Sano established weighted
Rellich-type inequalities on balls $B_R$ involving
$|x|^{-\alpha}$ and negative powers of
$\left(1-\left(\frac{|x|}{R}\right)^\gamma\right)$.
These inequalities improve the classical and geometric
Rellich inequalities.
We obtain corresponding identities with explicit remainder
terms in the cylindrical setting.
When $k=n$, the identities \eqref{unified-I} and
\eqref{unified-II} provide remainder formulae involving
the radial part of the Euclidean Laplacian.

Let $R>0$ and $c>0$. Then $0<1-\left(\frac{|x'|_k}{R}\right)^c\leq1$ in $B'(0,R)$. Moreover,
$1-\left(\frac{|x'|_k}{R}\right)^c$ behaves like $\frac{c\,(R-|x'|_k)}{R}$ as $|x'|_k\to R$, and
$R-|x'|_k=\operatorname{dist}(x,\partial B'(0,R))$. 

\begin{thm}\label{Unified Rellich identity}
Let $x=(x',x'')\in\mathbb{R}^k\times\mathbb{R}^{n-k}$ with $1\leq k\leq n$, let
$R>0$, $c>0$ and $\alpha\in\mathbb{R}$, and let
$f\in C_0^\infty(B'(0,R)\setminus\{x'=0\})$.
\begin{enumerate}[label=\textup{(\Roman*)}]
\item If $k+\alpha-4\neq0$, then
\begin{equation}\label{unified-I}
\begin{aligned}
&\left(\frac{c}{2}\right)^2
\left\|\frac{f}{|x'|_k^{\frac \alpha2}\left(1-\left(\frac{|x'|_k}{R}\right)^c\right)}\right\|_{L^2(B'(0,R))}^2+\frac{c(k-\alpha-c)}{2}
\left\|\frac{f}{|x'|_k^{\frac \alpha2}\left(1-\left(\frac{|x'|_k}{R}\right)^c\right)^{\frac 12}}\right\|_{L^2(B'(0,R))}^2\\
&+\left\|\frac{\partial_{r'}f}{|x'|_k^{\frac{\alpha-2}{2}}}\,
+\frac{c}{2}\,\frac{f}{|x'|_k^{\frac \alpha2}\left(1-\left(\frac{|x'|_k}{R}\right)^c\right)}\right\|_{L^2(B'(0,R))}^2\\
&=\frac{4}{(k+\alpha-4)^2}
\Biggl(\Biggl\|\frac{\Delta_{r,k}f}{|x'|_k^{\frac{\alpha-4}{2}}}
\Biggr\|_{L^2(B'(0,R))}^2-\Biggl\|\frac{\Delta_{r,k}f}{|x'|_k^{\frac{\alpha-4}{2}}}-\frac{k+\alpha-4}{2}\,\frac{\partial_{r'}f}{|x'|_k^{\frac{\alpha-2}{2}}}\,\Biggr\|_{L^2(B'(0,R))}^2\Biggr).
\end{aligned}
\end{equation}
\item The following identity holds:
\begin{equation}\label{unified-II}
\begin{aligned}
&\left(\frac{3c^2}{4}\right)^2
\left\|\frac{f}{|x'|_k^{\frac\alpha 2}\left(1-\left(\frac{|x'|_k}{R}\right)^c\right)^{2}}\right\|_{L^2(B'(0,R))}^2+\frac{3c^3(k-\alpha-3c)}{8}
\left\|\frac{f}{|x'|_k^{\frac \alpha 2}\left(1-\left(\frac{|x'|_k}{R}\right)^c\right)^{\frac 3 2}}\right\|_{L^2(B'(0,R))}^2\\
&+\frac{c(k-\alpha+2-c)}{2}
\left\|\frac{\partial_{r'}f}{|x'|_k^{\frac {\alpha-2} 2}\left(1-\left(\frac{|x'|_k}{R}\right)^c\right)^{\frac 12}}\,
\right\|_{L^2(B'(0,R))}^2+(k-1)(\alpha-3)\left\|\frac{\partial_{r'}f}{|x'|_k^{\frac {\alpha-2}{2}}}\,
\right\|_{L^2(B'(0,R))}^2\\
&+\left(\frac{c}{2}\right)^2
\Biggl\|\frac{\partial_{r'}f}{|x'|_k^{\frac{\alpha-2}{2}}\left(1-\left(\frac{|x'|_k}{R}\right)^c\right)}\,
+\frac{3c}{2}\,\frac{f}{|x'|_k^{\frac \alpha 2}\left(1-\left(\frac{|x'|_k}{R}\right)^c\right)^{2}}\Biggr\|_{L^2(B'(0,R))}^2\\
&+\Biggl\|\frac{\partial_{r'}^2 f}{|x'|_k^{\frac{\alpha-4}{2}}}
+\frac{c}{2}\,\frac{\partial_{r'}f}{|x'|_k^{\frac{\alpha-2}{2}}\left(1-\left(\frac{|x'|_k}{R}\right)^c\right)}\,
\Biggr\|_{L^2(B'(0,R))}^2=\left\|\frac{\Delta_{r,k}f}{|x'|_k^{\frac{\alpha-4}{2}}}\right\|_{L^2(B'(0,R))}^2 .
\end{aligned}
\end{equation}
\end{enumerate}
\end{thm}
Dropping the nonnegative terms, we obtain the following inequalities.

\begin{cor}\label{cor:unified}
Let $x=(x',x'')\in\mathbb{R}^k\times\mathbb{R}^{n-k}$ with $1\leq k\leq n$, let
$R>0$, $c>0$ and $\alpha\in\mathbb{R}$, and let
$f\in C_0^\infty(B'(0,R))$.
\begin{enumerate}[label=\textup{(\roman*)}]
\item If $c\leq k-\alpha$, then
\begin{multline}\label{unified-ineq-I}
\left(\frac{c\,(k+\alpha-4)}{4}\right)^2
\left\|\frac{f}{|x'|_k^{\frac \alpha2}\left(1-\left(\frac{|x'|_k}{R}\right)^c\right)}\right\|_{L^2(B'(0,R))}^2
\leq\left\|\frac{\Delta_{r,k}f}{|x'|_k^{\frac{\alpha-4}{2}}}\right\|_{L^2(B'(0,R))}^2 .
\end{multline}
\item If {$3\leq\alpha\leq k-3c$}, then
\begin{equation}\label{unified-ineq-II}
\left(\frac{3c^2}{4}\right)^2
\left\|\frac{f}{|x'|_k^{\frac \alpha 2}\left(1-\left(\frac{|x'|_k}{R}\right)^c\right)^{2}}\right\|_{L^2(B'(0,R))}^2
\leq\left\|\frac{\Delta_{r,k}f}{|x'|_k^{\frac{\alpha-4}{2}}}
\right\|_{L^2(B'(0,R))}^2 .
\end{equation}
\end{enumerate} The constant in \eqref{unified-ineq-I} is sharp when
$c=k-\alpha$, and the constant in
\eqref{unified-ineq-II} is sharp.
\end{cor}

\begin{rem}
\leavevmode
\begin{itemize}
\item
Let $k=n$. Then $B'(0,R)=B_R$, and for radial $f$, $\Delta_{r,n}f=\Delta f$. Thus, with $c=\gamma$, \eqref{unified-ineq-I} and \eqref{unified-ineq-II} recover the radial forms of 
\cite[Theorem 3.1]{Sano}. In particular, \eqref{unified-ineq-I} does not require the condition $\alpha>4-n$, which in \cite{Sano} is used to control the angular part. Moreover, for $n\geq2$, we apply Corollary~\ref{cor} with
weight exponent $(\alpha-4)/2$. Its hypothesis becomes
$(\alpha-2)^2\leq(n-1)^2+1$. Since $\alpha\leq n-c<n$,
the upper bound on $\alpha$ in this condition is automatic.
Combining the comparison with \eqref{unified-ineq-I} gives
the corresponding full-Laplacian inequality in the range
\[
2-\sqrt{(n-1)^{2}+1}\leq\alpha\leq n-c.
\]
At $\alpha=4-n$ the coefficient on the left-hand side vanishes.
At every other point of this range it is positive. Since
\[
2-\sqrt{(n-1)^{2}+1} <4- n,
\]
this extends the range $4-n<\alpha\leq n-c$ in
\cite[Theorem~3.1(I)]{Sano}.

As in \cite[Theorem~3.1]{Sano}, the inequalities
hold for test functions that need not vanish
near the origin. The extension in the cylindrical
setting follows from the cutoff argument in the
proof of Corollary~\ref{cor:unified}.

\item For $k\geq5$, $\alpha=4$ and $c=k-4$, inequality \eqref{unified-ineq-I} reads
\begin{equation*}
\left(\frac{k(k-4)}{4}\right)^2
\left\|\frac{f}{|x'|_k^{2}\left(1-\left(\frac{|x'|_k}{R}\right)^{k-4}\right)}\right\|_{L^2(B'(0,R))}^2\leq\left\|\Delta_{r,k}f\right\|_{L^2(B'(0,R))}^2 .
\end{equation*}
Since $0<1-\left(\frac{|x'|_k}{R}\right)^{k-4}\leq1$, this inequality is stronger than the
cylindrical analogue of the first inequality in \eqref{improve_discuss} on $B'(0,R)$, namely
\[
\left(\frac{k(k-4)}{4}\right)^2\left\|\frac{f}{|x'|_k^{2}}\right\|_{L^2(B'(0,R))}^2
\leq\left\|\Delta_{r,k}f\right\|_{L^2(B'(0,R))}^2 .
\]
\end{itemize}
\end{rem}
\begin{cor}\label{cor:full-sharp-range}
Let $2\leq k\leq n$, $R>0$, $\alpha<k$ and $r=|x'|_k$.
The inequality
\[
\left(\frac{(k-\alpha)(k+\alpha-4)}{4}\right)^2
\int_{B'(0,R)}
\frac{|f|^2}{r^\alpha(1-(r/R)^{k-\alpha})^2}\,dx
\leq
\int_{B'(0,R)}r^{4-\alpha}|\Delta_{x'}f|^2\,dx
\]
holds for every $f\in C_0^\infty(B'(0,R))$ if and only if
\[
\alpha\geq 2-\sqrt{(k-1)^2+1}.
\]
Throughout this range the constant is sharp.
\end{cor}
\begin{rem}
By Caldiroli and Musina \cite[Theorem~4.1]{CM12},
the sharp constant in the whole-space weighted Rellich
inequality is determined by the radial mode precisely when
$\alpha\geq 2-\sqrt{(k-1)^2+1}$, under the assumption
$\alpha<k$. Corollary~\ref{cor:full-sharp-range} shows
that the same sharp constant is preserved in this range
in the presence of the additional boundary singularity.
\end{rem}

The paper is organized as follows. In Section~\ref{sec:preliminaries} we recall the notation for homogeneous and stratified Lie groups.
Section~\ref{sec:proofs} contains the proofs of the cylindrical results.
In Section~\ref{sec:homogeneous} we extend the results to homogeneous Lie groups, and in
Section~\ref{sec:stratified} to stratified Lie groups.

\section{Preliminaries}\label{sec:preliminaries}

We recall the notation and basic formulae for homogeneous and
stratified Lie groups. For further background, see
\cite{FollandStein1982,FischerRuzhansky2016}.

A \emph{homogeneous Lie group} is a connected, simply connected Lie group $\mathbb G$ whose Lie algebra is equipped with a family of automorphic dilations $(D_r)_{r>0}$. If the dilation weights are $\nu_1,\ldots,\nu_m$, then
\[
Q:=\nu_1+\cdots+\nu_m
\]
is the homogeneous dimension. Haar measure scales according to $|D_r(E)|=r^Q|E|$. A homogeneous quasi-norm is a continuous function $|\cdot|:\mathbb G\to[0,\infty)$ satisfying
\[
|x|=0\iff x=0,
\qquad |D_rx|=r|x|,
\qquad |x^{-1}|=|x|.
\]
For such a quasi-norm, let
\[
\mathfrak S:=\{x\in\mathbb G:|x|=1\}.
\]
There is a positive Borel measure $\sigma$ on $\mathfrak S$ such that
\begin{equation}\label{prelim:polar}
\int_{\mathbb G}F(x)\,dx
=
\int_0^\infty\int_{\mathfrak S}F(D_ry)r^{Q-1}\,d\sigma(y)\,dr
\end{equation}
for every $F\in L^1(\mathbb G)$. We abbreviate $D_ry$ by $ry$ and define the radial derivative and radial second-order operator by
\[
\mathcal Rf(ry):=\frac{d}{dr}f(ry),
\qquad
\mathcal R_2f:=\mathcal R^2f+\frac{Q-1}{|x|}\mathcal Rf.
\]
Thus, after applying \eqref{prelim:polar}, all identities involving only $|x|$, $\mathcal R$, and $\mathcal R_2$ reduce to one-dimensional weighted identities with measure $r^{Q-1}\,dr$.

A \emph{stratified Lie group} is a homogeneous Lie group whose Lie algebra admits a decomposition
\[
\mathfrak g=V_1\oplus\cdots\oplus V_s,
\qquad [V_1,V_j]=V_{j+1},
\qquad V_{s+1}=\{0\}.
\]
Let $N:=\dim V_1$, and choose left-invariant vector fields $X_1,\ldots,X_N$ spanning the first stratum. In exponential coordinates we write
\[
x=(x',x^{(2)},\ldots,x^{(s)}),
\qquad x'\in\mathbb R^N,
\]
where the coordinates $x'=(x'_1,\dots,x'_N)$ of the first layer are taken with respect
to the basis $X_1(0),\dots,X_N(0)$. Then
$X_j=\partial_{x'_j}+\sum_{l\ge2}\sum_i p_{j,i}^{(l)}(x)\,\partial_{x^{(l)}_i}$ with polynomial
coefficients, so that $X_jx'_i=\delta_{ij}$. We use the horizontal gradient
\[
\nabla_H=(X_1,\ldots,X_N).
\]
For the Euclidean norm $|x'|$ of the first-layer coordinate, set
\[
\mathcal R_H:=\frac{x'\cdot\nabla_H}{|x'|},
\qquad
\mathcal R_{2,H}:=\mathcal R_H^2+\frac{N-1}{|x'|}\mathcal R_H.
\]
The left-invariant fields $X_j$ are divergence-free with respect to Haar measure. Moreover, because $X_j$ acts on functions of $x'$ as $\partial_{x'_j}$,
\begin{equation}\label{prelim:horizontal-div}
X_j|x'|=\frac{x'_j}{|x'|},
\qquad
\operatorname{div}_H\!\left(\frac{x'}{|x'|^\beta}\right)
=\frac{N-\beta}{|x'|^\beta}.
\end{equation}
These relations are the horizontal counterparts of the Euclidean radial identities used in the cylindrical part of the paper.

\section{Proofs of Main Results}\label{sec:proofs}
\begin{proof}[Proof of Theorem \ref{Th3.1}]
Before proceeding, observe that the second-order expression appearing below separates exactly into the cylindrical radial Laplacian and the weight correction:
\begin{equation}\label{radial-weight-separation}
\begin{aligned}
&\frac{1}{|x'|_k^{\frac{\alpha-4}{2}}}
\left[
{\partial_{r'}^2 f}
+\frac{k-\alpha/2+1}{|x'|_k}{\partial_{r'} f}
\right]=
\frac{\Delta_{r,k}f}{|x'|_k^{\frac{\alpha-4}{2}}}
-\frac{\alpha-4}{2}
\frac{{\partial_{r'} f}}{|x'|_k^{\frac{\alpha-2}{2}}},
\end{aligned}
\end{equation}
since $k-\frac{\alpha}{2}+1=k-1-\frac{\alpha-4}{2}$.

We split the rest of the proof into two cases: \(k\ne\alpha-1\) and \(k=\alpha-1\). It suffices to consider $\alpha\ne k$. Indeed, for fixed $f$
the support is compact and separated from the axis, so every term
in \eqref{3.1} depends continuously on $\alpha$. The case
$\alpha=k$ therefore follows by taking the limit. First, consider the case $k \neq \alpha-1$. Then we obtain
\begin{equation*}
\int_{\mathbb{R}^n}  \frac{|f|^{2}}{|x'|_k^{\alpha}} dx 
=\frac{1}{k-\alpha}   \int_{\mathbb{R}^n} |f|^{2}\operatorname{div}_k \left( \frac{x'}{|x'|_k^{\alpha}}\right)dx.
\end{equation*}
Applying integration by parts, we obtain
\begin{equation*}
\int_{\mathbb{R}^n}  \frac{|f|^{2}}{|x'|_k^{\alpha}} dx= -\frac{2}{k-\alpha}\operatorname{Re}\int_{\mathbb{R}^n}\overline{\frac{x'\cdot \nabla_k f}{|x'|_{k}^\alpha}}f dx.
\end{equation*}
This implies that
\begin{equation*}
\int_{\mathbb{R}^n}  \frac{|f|^{2}}{|x'|_k^{\alpha}} dx =-\frac{2}{k-\alpha} \operatorname{Re}  \int_{\mathbb{R}^n} \overline{{\partial_{r'}f}}f   \frac{1}{(k-\alpha+1)} \operatorname{div}_k\left(\frac{x'}{|x'|_k^{\alpha-1}}\right) dx.
\end{equation*}
Applying integration by parts once again, we obtain
\begin{equation}
\begin{aligned}\label{3.4}
&\int_{\mathbb{R}^n}  \frac{|f|^{2}}{|x'|_k^{\alpha}} dx =\frac{2}{(k-\alpha)(k-\alpha+1)}  \\
&\times\left(\operatorname{Re}\int_{\mathbb{R}^n}\frac{(x'\cdot \nabla_k f)\overline{(x'\cdot \nabla_k f)}}{|x'|_k^{\alpha}}dx +\operatorname{Re}\int_{\mathbb{R}^n}\overline{ {\partial_{r'}^2 f}} \cdot \frac{f}{|x'|_k^{\alpha-2}}dx\right)\\
&=\frac{2}{(k-\alpha)(k-\alpha+1)}\left(\left\|\frac{(x'\cdot \nabla_k )}{|x'|_k^{\frac{\alpha}{2}}} f\right\|_{L^2(\mathbb{R}^n)}^2 +\operatorname{Re}\int_{\mathbb{R}^{n}} \frac{f(x)}{|x'|_{k}^{\alpha-2}}\overline{{\partial_{r'}^2 f}}dx\right).
\end{aligned}
\end{equation}
The first term on the right-hand side of the last equality can be represented as
\begin{multline}\label{3.5}
\left\|\frac{(x'\cdot \nabla_k)}{|x'|_k^{\frac{\alpha}{2}}} f\right\|_{L^{2}(\mathbb{R}^n)}^{2}
=\left\| \frac{(x' \cdot \nabla_k )}{|x'|_k^{\frac{\alpha}{2}}}f -\frac{f}{|x'|_{k}^{\frac{\alpha}{2}}} + \frac{f}{|x'|^{\frac{\alpha}{2}}_k}\right\|_{L^{2}(\mathbb{R}^n)}^{2}\\=\left\|\left(\frac{x' \cdot \nabla_k}{|x'|^{\frac{\alpha}{2}-1}_k}\right)\left(\frac{f}{|x'|_k}\right)+\frac{f}{|x'|_k^{\frac{\alpha}{2}}}\right\|_{L^{2}(\mathbb{R}^n)}^{2} =\left\|\left(\frac{x' \cdot \nabla_k}{|x'|^{\frac{\alpha}{2}-1}_k}\right)\left(\frac{f}{|x'|_k}\right)\right\|_{L^{2}(\mathbb{R}^n)}^{2}\\+2 \operatorname{Re}\left\langle\left(\frac{x' \cdot \nabla_k}{|x'|^{\frac{\alpha}{2}-1}_k} \right)\left(\frac{f}{|x'|_k}\right), \frac{f}{|x'|^{\frac{\alpha}{2}}_k}\right\rangle +\left\|\frac{f}{|x'|_k^{\frac{\alpha}{2}}}\right\|_{L^{2}(\mathbb{R}^n)}^{2} .
\end{multline}
We now use the weighted Hardy identity
\begin{equation}\label{3.2}
\left(\frac{k-\beta}{2}\right)^2\left\|\frac{f}{|x'|_k^{\frac{\beta}{2}}}\right\|_{L^{2}(\mathbb{R}^n)}^{2}
=\left\|\frac{\partial_{r'}f}{|x'|_k^{\frac{\beta-2}{2}}}\right\|_{L^{2}(\mathbb{R}^n)}^{2}
-\left\|\frac{\partial_{r'}f}{|x'|_k^{\frac{\beta-2}{2}}}+\frac{k-\beta}{2}\,\frac{f}{|x'|_k^{\frac{\beta}{2}}}\right\|_{L^{2}(\mathbb{R}^n)}^{2},
\end{equation}
which holds for every $\beta\in\mathbb R$ and every $f\in C_0^\infty(\mathbb R^n\setminus\{x'=0\})$.
This is the case $p=2$ of \cite[Theorem~2]{KY24}. Applying \eqref{3.2} with
$\frac{f}{|x'|_k}$ in place of $f$ and $\beta=\alpha-2$, we arrive at
\begin{multline*}
\left(\frac{k-\alpha+2}{2}\right)^{2}\left\|\frac{f}{|x'|_k^{\frac{\alpha}{2}}}\right\|_{L^{2}(\mathbb{R}^n)}^{2}=\left\| \left(\frac{x' \cdot \nabla_k}{|x'|^{\frac{\alpha}{2}-1}_k} \right) \left(\frac{f}{|x'|_k}\right)\right\|_{L^{2}(\mathbb{R}^n)}^{2}\\-\left\|\left(\frac{x' \cdot \nabla_k}{|x'|^{\frac{\alpha}{2}-1}_k} \right)\left(\frac{f}{|x'|_{k}}\right)+\frac{k-\alpha+2}{2}\frac{f}{|x'|^{\frac{\alpha}{2}}_{k}}\right\|_{L^{2}(\mathbb{R}^n)}^{2},
\end{multline*}
where the last term can be rewritten as follows
\begin{multline}\label{3.6}
\left(\frac{k-\alpha+2}{2}\right)^{2}\left\|\frac{f}{|x'|_k^{\frac{\alpha}{2}}}\right\|_{L^{2}(\mathbb{R}^n)}^{2}=\left\| \left(\frac{x' \cdot \nabla_k}{|x'|^{\frac{\alpha}{2}-1}_k} \right) \left(\frac{f}{|x'|_k}\right)\right\|_{L^{2}(\mathbb{R}^n)}^{2}\\-\left\||x'|_k^{\frac{-k+2}{2}} {\partial_{r'}}\left(|x'|_k^{\frac{k-\alpha+2}{2}-1} f\right)\right\|_{L^{2}(\mathbb{R}^n)}^{2}.
\end{multline}
The first term on the right-hand side of the last equality coincides with the first term on the right-hand side of \eqref{3.5}.

The aim is now to compute the scalar product
\begin{multline*}
2 \operatorname{Re}\left\langle\left(\frac{x' \cdot \nabla_k}{|x'|^{\frac{\alpha}{2}-1}_k} \right)\left(\frac{f}{|x'|_k}\right), \frac{f}{|x'|_k^{\frac{\alpha}{2}}}\right\rangle  \\=2\operatorname{Re}\int_{\mathbb{R}^n} \left(\frac{x' \cdot \nabla_k}{|x'|^{\frac{\alpha}{2}-1}_k} \right)\left(\frac{f}{|x'|_k}\right) \cdot \overline{\frac{f}{|x'|_k^{\frac{\alpha}{2}}}} dx=
\int_{\mathbb{R}^n} \frac{x'}{|x'|_k^{\alpha-2}} \nabla_k\left(\frac{|f|^{2}}{|x'|_k^{2}}\right) dx.
\end{multline*}
Applying integration by parts implies
\begin{equation}\label{3.7}
\begin{split}
&2 \operatorname{Re}\left\langle\left(\frac{x' \cdot \nabla_k}{|x'|^{\frac{\alpha}{2}-1}_k} \right)\left(\frac{f}{|x'|_k}\right), \frac{f}{|x'|_k^{\frac{\alpha}{2}}}\right\rangle  \\&=-\int_{\mathbb{R}^n} \operatorname{div}_{k} \left(\frac{x'}{|x'|_k^{\alpha-2}}\right)\frac{|f|^2}{|x'|_k^2} dx \\&=- \int_{\mathbb{R}^n}\sum_{{j=1}}^{k} \left( \frac{1}{|x'|_k^{\alpha-2}}-(\alpha-2)\frac{x'_{j}}{|x'|_k^{\alpha-1} }\cdot \frac{x'_{j}}{|x'|_k} \right)\frac{|f|^2}{|x'|_k^2} dx
\\&=-\int_{\mathbb{R}^n}\left(\frac{k}{|x'|_k^{\alpha-2}}-\frac{\alpha-2}{|x'|_k^{\alpha-2}}\right)\frac{|f|^2}{|x'|_k^2}dx
= -(k-\alpha+2)\left\|\frac{f}{|x'|_k^{\frac{\alpha}{2}}}\right\|_{L^2(\mathbb{R}^n)}^{2}.    
\end{split}
\end{equation}
Combining \eqref{3.5}, \eqref{3.6}, and \eqref{3.7}, we obtain
\begin{equation}\label{3.8}
\begin{split}
\left\|\frac{(x' \cdot \nabla_k)}{|x'|^{\frac{\alpha}{2}}_k}f\right\|_{L^{2}(\mathbb{R}^n)}^{2}
&=\left(\frac{k-\alpha+2}{2}\right)^2 \left\|\frac{f}{|x'|_k^{\frac{\alpha}{2}}}\right\|_{L^{2}(\mathbb{R}^n)}^{2} + \left\||x'|_k^{\frac{-k+2}{2}} {\partial_{r'}}\left(|x'|_k^{\frac{k-\alpha+2}{2}-1} f\right)\right\|_{L^{2}(\mathbb{R}^n)}^{2}\\&-(k-\alpha+2)\left\|\frac{f}{|x'|_k^{\frac{\alpha}{2}}}\right\|_{L^{2}(\mathbb{R}^n)}^{2}+\left\|\frac{f}{|x'|_k^{\frac{\alpha}{2}}}\right\|_{L^{2}(\mathbb{R}^n)}^{2}\\&=\left(\frac{k-\alpha}{2}\right)^{2}\left\|\frac{f}{|x'|_k^{\frac{\alpha}{2}}}\right\|_{L^{2}(\mathbb{R}^n)}^{2} +\left\||x'|_k^{\frac{-k+2}{2}} {\partial_{r'}}\left(|x'|_k^{\frac{k-\alpha+2}{2}-1} f\right)\right\|_{L^{2}(\mathbb{R}^n)}^{2}.
\end{split}
\end{equation}
The second term on the right-hand side of \eqref{3.4} can be represented as
\begin{equation}\label{3.9}
\begin{aligned}
&\operatorname{Re} \int_{\mathbb{R}^n} \frac{f(x)}{|x'|_k^{\alpha-2}} \overline{{\partial_{r'}^2 f(x)}} dx=\operatorname{Re}\int_{\mathbb{R}^n}\frac{f(x)}{|x'|_k^{\alpha-2}}\overline{{\partial_{r'}^2 f(x)}} dx \\ 
&+\left(k-\frac{\alpha}{2}+1\right)\operatorname{Re}\int_{\mathbb{R}^n}\frac{f(x)}{|x'|_k^{\alpha-1}}\cdot \overline{{\partial_{r'} f(x)}} dx - \left(k-\frac{\alpha}{2}+1\right)\operatorname{Re}\int_{\mathbb{R}^n}\frac{f(x)}{|x'|_k^{\alpha-1}}\cdot\overline{{\partial_{r'} f(x)}} dx \\ 
&=\operatorname{Re}\int_{\mathbb{R}^{n}}\frac{f(x)}{|x'|_{k}^{\alpha-2}}\overline{\left({\partial_{r'}^2 f(x)}+\frac{k-\frac{\alpha}{2}+1}{|x'|_{k}}{\partial_{r'} f(x)}\right)}dx\\
&-\left(k-\frac{\alpha}{2}+1\right)\operatorname{Re}\int_{\mathbb{R}^{n}}\frac{f(x)}{|x'|_{k}^{\alpha-1}}\overline{{\partial_{r'} f(x)}}dx,
\end{aligned}
\end{equation}

where the last integral is given by
\begin{equation}\label{111}
\operatorname{Re}\int_{\mathbb{R}^{n}}\frac{f(x)}{|x'|_{k}^{\alpha-1}}
\overline{{\partial_{r'} f(x)}}\,dx
=\frac{1}{2}\operatorname{Re}\int_{\mathbb{R}^{n}}
\frac{x'}{|x'|_{k}^{\alpha}}\cdot\nabla_{k}(|f|^{2})\,dx
=-\frac{k-\alpha}{2}\left\|\frac{f}{|x'|_{k}^{\frac{\alpha}{2}}}\right\|_{L^{2}(\mathbb{R}^{n})}^{2}.
\end{equation}
Substituting \eqref{3.8}, \eqref{3.9} and \eqref{111} into \eqref{3.4}, we get
\begin{equation*}
\begin{split}
&\int_{\mathbb{R}^n} \frac{|f(x)|^{2}}{|x'|_k^{\alpha}} dx =\frac{2}{(k-\alpha)(k-\alpha+1)}\left(\left(\frac{k-\alpha}{2}\right)^{2}\left\|\frac{f}{|x'|_k^{\frac{\alpha}{2}}}\right\|_{L^{2}(\mathbb{R}^n)}^{2}\right.\\&\left. +\left\||x'|_k^{\frac{-k+2}{2}} {\partial_{r'}}\left(|x'|_k^{\frac{k-\alpha+2}{2}-1} f\right)\right\|_{L^{2}(\mathbb{R}^n)}^{2} + \operatorname{Re} \int_{\mathbb{R}^n} \frac{f(x)}{|x'|_k^{\alpha-2}} \overline{ \left( {\partial_{r'}^2 f(x)}+\frac{k-\frac{\alpha}{2}+1}{|x'|_k} {\partial_{r'} f(x)}\right)} dx \right.\\&\left.+\left(k-\frac{\alpha}{2}+1\right)\left(\frac{k-\alpha}{2}\right)\left\|\frac{f}{|x'|_k^{\frac{\alpha}{2}}}\right\|_{L^{2}(\mathbb{R}^n)}^{2} \right)\\&= \frac{2}{(k-\alpha)(k-\alpha+1)}\left(\left(\frac{(k-\alpha)^2}{4}+\frac{(k-\frac{\alpha}{2}+1)(k-\alpha)}{2}\right)\left\|\frac{f}{|x'|_k^{\frac{\alpha}{2}}}\right\|_{L^{2}(\mathbb{R}^n)}^{2}\right. \\&\left. + \operatorname{Re} \int_{\mathbb{R}^n} \frac{f(x)}{|x'|_k^{\alpha-2}} \overline{ \left( {\partial_{r'}^2 f(x)}+\frac{k-\frac{\alpha}{2}+1}{|x'|_k} {\partial_{r'} f(x)}\right)} dx+\left\||x'|_k^{\frac{-k+2}{2}} {\partial_{r'}}\left(|x'|_k^{\frac{k-\alpha+2}{2}-1} f\right)\right\|_{L^{2}(\mathbb{R}^n)}^{2}\right),
\end{split}
\end{equation*}
then we find
\begin{multline}\label{3.11}
\left\|\frac{f}{|x'|_k^{\frac{\alpha}{2}}}\right\|_{L^{2}(\mathbb{R}^n)}^{2}
=-\frac{4}{k(k-\alpha)}\operatorname{Re} \int_{\mathbb{R}^n} \frac{f(x)}{|x'|_k^{\frac{\alpha}{2}}}\frac{1}{|x'|_{k}^{\frac{\alpha-4}{2}}} \overline{\left({\partial_{r'}^2 f(x)}+\frac{k-\frac{\alpha}{2}+1}{|x'|_k} {\partial_{r'} f(x)}\right)} dx \\-\frac{4}{k(k-\alpha)}\left\||x'|_k^{\frac{-k+2}{2}} {\partial_{r'}}\left(|x'|_k^{\frac{k-\alpha+2}{2}-1} f\right)\right\|_{L^{2}(\mathbb{R}^n)}^{2} .
\end{multline}
Recall the following equivalence from \cite[Lemma 1.4]{STH2017}:
\begin{equation}\label{lem}
\left\|u\right\|^2=-c\operatorname{Re} \langle u,v \rangle +b \;\; \Leftrightarrow \;\; \frac{1}{c^2}\left\|u\right\|^2=\left\|v\right\|^2-\left\|v+\frac{1}{c}u\right\|^2+\frac{2b}{c^2}.
\end{equation}
Taking
$$
X=L^{2}(\mathbb{R}^n),\quad u=\frac{f}{|x'|_k^{\frac{\alpha}{2}}},\quad
v=\frac{\Delta_{r,k}f}{|x'|_k^{\frac{\alpha-4}{2}}}
-\frac{\alpha-4}{2}\frac{{\partial_{r'} f}}{|x'|_k^{\frac{\alpha-2}{2}}}, \quad
c=\frac{4}{k(k-\alpha)},
$$
and
$$
b=-c\left\||x'|_k^{\frac{-k+2}{2}} {\partial_{r'}}\left(|x'|_k^{\frac{k-\alpha+2}{2}-1} f\right)\right\|_{L^{2}(\mathbb{R}^n)}^{2},
$$
it follows that the identity \eqref{3.11} is equivalent to 
\begin{equation*}
\begin{aligned}
\left(\frac{k(k-\alpha)}{4}\right)^{2}\left\|\frac{f}{|x'|_k^{\frac{\alpha}{2}}}\right\|_{L^{2}(\mathbb{R}^n)}^{2}&=\left\|\frac{\Delta_{r,k}f}{|x'|_k^{\frac{\alpha-4}{2}}}
-\frac{\alpha-4}{2}\frac{{\partial_{r'} f}}{|x'|_k^{\frac{\alpha-2}{2}}}\right\|_{L^{2}(\mathbb{R}^n)}^{2}\\
&-\left\|\frac{k(k-\alpha)}{4}\frac{f}{|x'|_k^{\frac{\alpha}{2}}}+\frac{\Delta_{r,k}f}{|x'|_k^{\frac{\alpha-4}{2}}}
-\frac{\alpha-4}{2}\frac{{\partial_{r'} f}}{|x'|_k^{\frac{\alpha-2}{2}}}\right\|_{L^{2}(\mathbb{R}^n)}^{2} \\
&-\frac{k(k-\alpha)}{2}\left\||x'|_k^{\frac{-k+2}{2}} {\partial_{r'}}\left(|x'|_k^{\frac{k-\alpha+2}{2}-1} f\right)\right\|_{L^{2}(\mathbb{R}^n)}^{2},
\end{aligned}
\end{equation*}
where the last term is given by
\begin{equation*}
\left\||x'|_k^{\frac{-k+2}{2}} {\partial_{r'}}\left(|x'|_k^{\frac{k-\alpha+2}{2}-1} f\right)\right\|_{L^{2}(\mathbb{R}^n)}^{2}=\left\|\frac{k-\alpha}{2}\frac{f}{|x'|_k^{\frac{\alpha}{2}}}+\frac{{\partial_{r'} f}}{|x'|_k^{\frac{\alpha-2}{2}}}\right\|_{L^{2}(\mathbb{R}^n)}^{2}.
\end{equation*}
Using the simplification above, we rewrite the last term, and therefore the identity \eqref{3.11} can be written as
\begin{equation*}
\begin{aligned}
\left(\frac{k(k-\alpha)}{4}\right)^2 \left\|\frac{f}{|x'|_k^{\frac{\alpha}{2}}}\right\|_{L^2(\mathbb{R}^n)}^2
&= \left\| \frac{\Delta_{r,k}f}{|x'|_k^{\frac{\alpha-4}{2}}}
-\frac{\alpha-4}{2}\frac{{\partial_{r'} f}}{|x'|_k^{\frac{\alpha-2}{2}}} \right\|_{L^2(\mathbb{R}^n)}^2 \\
&- \left\| \frac{k(k-\alpha)}{4} \frac{f}{|x'|_k^{\frac{\alpha}{2}}} + \frac{\Delta_{r,k}f}{|x'|_k^{\frac{\alpha-4}{2}}}
-\frac{\alpha-4}{2}\frac{{\partial_{r'} f}}{|x'|_k^{\frac{\alpha-2}{2}}} \right\|_{L^2(\mathbb{R}^n)}^2 \\
&- \frac{k(k-\alpha)}{2} \left\| \frac{k-\alpha}{2} \frac{f}{|x'|_k^{\frac{\alpha}{2}}} + \frac{{\partial_{r'} f}}{|x'|_k^{\frac{\alpha-2}{2}}} \right\|_{L^2(\mathbb{R}^n)}^2.
\end{aligned}
\end{equation*}
Now, consider the case $k=\alpha-1$. 
We have the following identity:
\begin{equation}\label{3.12}
\left\|\frac{x'\cdot\nabla_k}{|x'|_{k}^{\frac{k+1}{2}}}f\right\|_{L^{2}(\mathbb{R}^n)}^{2}=-\operatorname{Re}\left\langle\frac{f}{|x'|_{k}^{k-1}},{\partial_{r'}^2 f}\right\rangle.
\end{equation}
Next, we calculate the left-hand side of \eqref{3.12} in the following way:
\begin{multline}\label{3.13}
\left\|\frac{x'\cdot \nabla_k}{|x'|_k^{\frac{k+1}{2}}} f\right\|_{L^{2}(\mathbb{R}^n)}^{2}
=\left\| \frac{x' \cdot \nabla_k }{|x'|_k^{\frac{k+1}{2}}}f -\frac{f}{|x'|_{k}^{\frac{k+1}{2}}} + \frac{f}{|x'|^{\frac{k+1}{2}}_k}\right\|_{L^{2}(\mathbb{R}^n)}^{2}\\=\left\|\left(\frac{x' \cdot \nabla_k}{|x'|^{\frac{k+1}{2}-1}_k}\right)\left(\frac{f}{|x'|_k}\right)+\frac{f}{|x'|_k^{\frac{k+1}{2}}}\right\|_{L^{2}(\mathbb{R}^n)}^{2} =\left\|\left(\frac{x' \cdot \nabla_k}{|x'|^{\frac{k+1}{2}-1}_k}\right)\left(\frac{f}{|x'|_k}\right)\right\|_{L^{2}(\mathbb{R}^n)}^{2}\\+2 \operatorname{Re}\left\langle\left(\frac{x' \cdot \nabla_k}{|x'|^{\frac{k+1}{2}-1}_k} \right)\left(\frac{f}{|x'|_k}\right), \frac{f}{|x'|^{\frac{k+1}{2}}_k}\right\rangle +\left\|\frac{f}{|x'|_k^{\frac{k+1}{2}}}\right\|_{L^{2}(\mathbb{R}^n)}^{2} .
\end{multline}
Here, we replaced $f$ by $\frac{f}{|x'|_{k}}$ and $\beta$ by $\alpha-2$ in \eqref{3.2} when $\alpha=k+1$, yielding
\begin{multline}\label{3.15}
\left\| \left(\frac{x' \cdot \nabla_k}{|x'|^{\frac{k+1}{2}-1}_k} \right) \left(\frac{f}{|x'|_k}\right)\right\|_{L^{2}(\mathbb{R}^n)}^{2}={\frac{1}{4}}\left\|\frac{f}{|x'|_k^{\frac{k+1}{2}}}\right\|_{L^{2}(\mathbb{R}^n)}^{2}+\left\||x'|_k^{\frac{-k+2}{2}} {\partial_{r'}}\left(|x'|_k^{-\frac{1}{2}} f\right)\right\|_{L^{2}(\mathbb{R}^n)}^{2} .
\end{multline}
Also, calculating the scalar product 
\begin{equation*}
\begin{split}
2 \operatorname{Re}\left\langle\left(\frac{x' \cdot \nabla_k}{|x'|^{\frac{k+1}{2}-1}_k} \right)\left(\frac{f}{|x'|_k}\right), \frac{f}{|x'|_k^{\frac{k+1}{2}}}\right\rangle  =&2\operatorname{Re}\int_{\mathbb{R}^n} \left(\frac{x' \cdot \nabla_k}{|x'|^{\frac{k+1}{2}-1}_k} \right)\left(\frac{f}{|x'|_k}\right) \cdot \overline{\frac{f}{|x'|_k^{\frac{k+1}{2}}}} dx\\&=
\int_{\mathbb{R}^n} \frac{x'}{|x'|_k^{k-1}} \nabla_k\left(\frac{|f|^{2}}{|x'|_k^{2}}\right) dx 
\end{split}
\end{equation*}
and integrating by parts, we obtain 
\begin{equation}\label{3.14}
2 \operatorname{Re}\left\langle\left(\frac{x' \cdot \nabla_k}{|x'|^{\frac{k+1}{2}-1}_k} \right)\left(\frac{f}{|x'|_k}\right), \frac{f}{|x'|_k^{\frac{k+1}{2}}}\right\rangle  
=-\left\|\frac{f}{|x'|_k^{\frac{k+1}{2}}}\right\|_{L^2(\mathbb{R}^n)}^{2}. 
\end{equation}

Substituting \eqref{3.14} and \eqref{3.15} into \eqref{3.13}, we obtain
\begin{equation}\label{3.16}
\left\| \frac{x' \cdot \nabla_k}{|x'|^{\frac{k+1}{2}}_k} f\right\|_{L^{2}(\mathbb{R}^n)}^{2}
= \frac{1}{4}\left\|\frac{f}{|x'|_k^{\frac{k+1}{2}}}\right\|_{L^{2}(\mathbb{R}^n)}^{2} +\left\||x'|_k^{\frac{-k+2}{2}} {\partial_{r'}}\left(|x'|_k^{-\frac{1}{2}} f\right)\right\|_{L^{2}(\mathbb{R}^n)}^{2}.
\end{equation}
The right-hand side of \eqref{3.12} can be rewritten as
\begin{multline}\label{3.17}
\operatorname{Re}\left\langle\frac{f}{|x'|_{k}^{k-1}},{\partial_{r'}^2 f}\right\rangle = \operatorname{Re} \int_{\mathbb{R}^n} \frac{f(x)}{|x'|_k^{k-1}} \overline{ {\partial_{r'}^2 f(x)}} dx +\left(\frac{k+1}{2}\right)\operatorname{Re}\int_{\mathbb{R}^{n}}\frac{f(x)}{|x'|_{k}^{k}}\overline{{\partial_{r'} f(x)}}dx\\-\left(\frac{k+1}{2}\right)\operatorname{Re}\int_{\mathbb{R}^{n}}\frac{f(x)}{|x'|_{k}^{k}}\overline{{\partial_{r'} f(x)}}dx
\\= \operatorname{Re} \int_{\mathbb{R}^n} \frac{f(x)}{|x'|_k^{k-1}} \overline{ \left({\partial_{r'}^2 f(x)}+\frac{k+1}{2|x'|_{k}}{\partial_{r'} f(x)} \right)} dx -\left(\frac{k+1}{2}\right)\operatorname{Re}\int_{\mathbb{R}^{n}}\frac{f(x)}{|x'|_{k}^{k}}\overline{{\partial_{r'} f(x)}}dx.
\end{multline}
Here, the last term can be simplified as follows
\begin{equation}\label{3.18} 
\begin{split}
\operatorname{Re} \int_{\mathbb{R}^n} \frac{f(x)}{|x'|_k^{k}} \overline{{\partial_{r'} f(x)}} dx=\frac{1}{2}\int_{\mathbb{R}^n} \frac{x'}{|x'|_k^{k+1}} \cdot \nabla_{k}\left(|f|^{2}\right) dx\\=
\operatorname{Re} \int_{\mathbb{R}^n} \frac{f(x)}{|x'|_k^{k}} \overline{{\partial_{r'} f(x)}} dx =\frac{1}{2}\left\|\frac{f}{|x'|_k^{\frac{k+1}{2}}}\right\|_{L^{2}(\mathbb{R}^n)}^{2}.
\end{split}
\end{equation} 
Substituting \eqref{3.18} into \eqref{3.17}, we obtain
\begin{equation}\label{3.19}
\begin{aligned}
\operatorname{Re}\left\langle\frac{f}{|x'|_{k}^{k-1}},{\partial_{r'}^2 f}\right\rangle &=\operatorname{Re} \int_{\mathbb{R}^n} \frac{f(x)}{|x'|_k^{k-1}} \overline{ \left({\partial_{r'}^2 f(x)}+\frac{k+1}{2|x'|_{k}} {\partial_{r'} f(x)} \right)} dx \\
&-\left( \frac{k+1}{4}\right)\left\|\frac{f}{|x'|_{k}^{\frac{k+1}{2}}}\right\|_{L^{2}(\mathbb{R}^n)}^{2}.
\end{aligned}
\end{equation}
Substituting \eqref{3.16} and \eqref{3.19} into \eqref{3.12}, we obtain 
\begin{multline*}
\frac{1}{4}\left\|\frac{f}{|x'|_{k}^{\frac{k+1}{2}}}\right\|_{L^{2}(\mathbb{R}^n)}^{2}+\left\|\frac{{\partial_{r'} f}}{|x'|_{k}^{\frac{k-1}{2}}}(x) -\frac{1}{2}\frac{f}{|x'|_{k}^{\frac{k+1}{2}}}\right\|_{L^{2}(\mathbb{R}^n)}^{2}\\=-\operatorname{Re} \int_{\mathbb{R}^n} \frac{f(x)}{|x'|_k^{\frac{k+1}{2}}}\frac{1}{|x'|_k^{\frac{k-3}{2}}} \overline{ \left( {\partial_{r'}^2 f(x)}+\frac{k+1}{2|x'|_{k}}{\partial_{r'} f(x)} \right)} dx+\frac{k+1}{4}\left\|\frac{f}{|x'|_{k}^{\frac{k+1}{2}}}\right\|_{L^{2}(\mathbb{R}^n)}^{2}.
\end{multline*}
Collecting similar terms gives
\begin{equation}\label{3.20}
\begin{split}
\left\|\frac{f}{|x'|_{k}^{\frac{k+1}{2}}}\right\|_{L^{2}(\mathbb{R}^n)}^{2}&=\frac{4}{k}\operatorname{Re}\left\langle\frac{f}{|x'|_{k}^{\frac{k+1}{2}}},\frac{\Delta_{r,k}f}{|x'|_k^{\frac{k-3}{2}}}
-\frac{k-3}{2}\frac{{\partial_{r'} f}}{|x'|_k^{\frac{k-1}{2}}}\right\rangle\\& +\frac{4}{k}\left\|\frac{{\partial_{r'} f}}{|x'|_{k}^{\frac{k-1}{2}}}(x)-\frac{1}{2}\frac{f}{|x'|_{k}^{\frac{k+1}{2}}}\right\|_{L^{2}(\mathbb{R}^n)}^{2}.
\end{split}
\end{equation}
Using \eqref{lem} with 
$$
X=L^2(\mathbb{R}^n),\quad u=\frac{f}{|x'|_k^{\frac{k+1}{2}}}, \quad
v=\frac{\Delta_{r,k}f}{|x'|_k^{\frac{k-3}{2}}}
-\frac{k-3}{2}\frac{{\partial_{r'} f}}{|x'|_k^{\frac{k-1}{2}}},\quad
c=-\frac{4}{k},
$$
and 
$$
b=-c\left\|\frac{{\partial_{r'} f}}{|x'|_{k}^{\frac{k-1}{2}}}-\frac{1}{2}\frac{f}{|x'|_{k}^{\frac{k+1}{2}}}\right\|_{L^{2}(\mathbb{R}^n)}^{2},
$$
the identity \eqref{3.20} is equivalent to the identity
\begin{multline*}
\left(\frac{k}{4}\right)^{2}\left\|\frac{f}{|x'|_{k}^{\frac{k+1}{2}}}\right\|_{L^{2}(\mathbb{R}^n)}^{2}=\left\|\frac{\Delta_{r,k}f}{|x'|_k^{\frac{k-3}{2}}}
-\frac{k-3}{2}\frac{{\partial_{r'} f}}{|x'|_k^{\frac{k-1}{2}}}\right\|_{L^{2}(\mathbb{R}^n)}^{2}\\-\left\|\frac{\Delta_{r,k}f}{|x'|_k^{\frac{k-3}{2}}}
-\frac{k-3}{2}\frac{{\partial_{r'} f}}{|x'|_k^{\frac{k-1}{2}}}-\frac{k}{4} \frac{f}{|x'|_{k}^{\frac{k+1}{2}}}\right\|_{L^{2}(\mathbb{R}^n)}^{2}+\frac{k}{2} \left\|\frac{{\partial_{r'} f}}{|x'|_{k}^{\frac{k-1}{2}}}-\frac{1}{2}\frac{f}{|x'|_{k}^{\frac{k+1}{2}}}\right\|_{L^{2}(\mathbb{R}^n)}^{2}
\end{multline*}
which concludes the proof of the auxiliary decomposition in the case $k=\alpha-1$.

It remains to isolate the weighted norm of the radial Laplacian. 
We claim that
\begin{equation}\label{cross-radial}
\operatorname{Re}\left\langle \frac{\Delta_{r,k}f}{|x'|_k^{\frac{\alpha-4}{2}}},\frac{{\partial_{r'} f}}{|x'|_k^{\frac{\alpha-2}{2}}}\right\rangle
=
\frac{k+\alpha-4}{2}\left\|\frac{{\partial_{r'} f}}{|x'|_k^{\frac{\alpha-2}{2}}}\right\|_{L^2(\mathbb{R}^n)}^2.
\end{equation}
Indeed, writing $x'=r\omega$ and $g={\partial_{r'} f}$, Fubini's theorem and integration by parts in $r$ give
\begin{align*}
\operatorname{Re}\left\langle \frac{\Delta_{r,k}f}{|x'|_k^{\frac{\alpha-4}{2}}},\frac{{\partial_{r'} f}}{|x'|_k^{\frac{\alpha-2}{2}}}\right\rangle
&=\operatorname{Re}\int
r^{-(\alpha-3)}
\left(\partial_r g+\frac{k-1}{r}g\right)\overline{g}\,dx\\
&=\left(-\frac{k-\alpha+2}{2}+k-1\right)
\int r^{-(\alpha-2)}|g|^2\,dx\\
&=\frac{k+\alpha-4}{2}\left\|\frac{{\partial_{r'} f}}{|x'|_k^{\frac{\alpha-2}{2}}}\right\|_{L^2(\mathbb{R}^n)}^2,
\end{align*}
where $r=|x'|_k$ and the integration by parts is carried out in $r$ for fixed
$\omega\in\mathbb S^{k-1}$ and $x''\in\mathbb R^{n-k}$. Consequently,
\begin{align*}
\left\| \frac{\Delta_{r,k}f}{|x'|_k^{\frac{\alpha-4}{2}}}
-\frac{\alpha-4}{2}\frac{{\partial_{r'} f}}{|x'|_k^{\frac{\alpha-2}{2}}} \right\|_{L^2(\mathbb{R}^n)}^2
&=\left\| \frac{\Delta_{r,k}f}{|x'|_k^{\frac{\alpha-4}{2}}}\right\|_{L^2(\mathbb{R}^n)}^2+\left(\frac{\alpha-4}{2}\right)^2\left\|\frac{{\partial_{r'} f}}{|x'|_{k}^{\frac{\alpha-2}{2}}}\right\|_{L^2(\mathbb{R}^n)}^2\\
&-(\alpha-4)\operatorname{Re}\left\langle \frac{\Delta_{r,k}f}{|x'|_k^{\frac{\alpha-4}{2}}},\frac{{\partial_{r'} f}}{|x'|_{k}^{\frac{\alpha-2}{2}}}\right\rangle\\
&=\left\|\frac{\Delta_{r,k}f}{|x'|_k^{\frac{\alpha-4}{2}}}\right\|_{L^2(\mathbb{R}^n)}^2
-\frac{(\alpha-4)(2k+\alpha-4)}{4}\left\|\frac{{\partial_{r'} f}}{|x'|_{k}^{\frac{\alpha-2}{2}}}\right\|_{L^2(\mathbb{R}^n)}^2.
\end{align*}
Substituting this equality into the auxiliary decomposition proved above yields exactly \eqref{3.1}. This completes the proof.
\end{proof}

\begin{proof}[Proof of Corollary~\ref{cor:improved}]
We use
\[
\operatorname{div}_k\Big(\frac{x'}{|x'|_k^{\beta}}\Big)=\frac{k-\beta}{|x'|_k^{\beta}},
\qquad \beta\in\mathbb R .
\]

Since $2\operatorname{Re}\big(\partial_{r'}f\,\overline f\big)=\partial_{r'}|f|^2
=\frac{x'}{|x'|_k}\cdot\nabla_k|f|^2$, we have
\begin{equation}\label{cor13-1}
\operatorname{Re}\left\langle\frac{\partial_{r'}f}{|x'|_k^{\frac{\alpha-2}{2}}},
\frac{f}{|x'|_k^{\frac{\alpha}{2}}}\right\rangle
=\frac12\int_{\mathbb R^n}\frac{x'}{|x'|_k^{\alpha}}\cdot\nabla_k|f|^2\,dx
=-\frac{k-\alpha}{2}\left\|\frac{f}{|x'|_k^{\frac{\alpha}{2}}}\right\|_{L^2(\mathbb{R}^n)}^2 .
\end{equation}
Similarly, since $2\operatorname{Re}\big(\partial_{r'}^2f\,\overline{\partial_{r'}f}\big)
=\frac{x'}{|x'|_k}\cdot\nabla_k|\partial_{r'}f|^2$ and
$\Delta_{r,k}f=\partial_{r'}^2f+\frac{k-1}{|x'|_k}\partial_{r'}f$, we obtain
\begin{equation}\label{cor13-2}
\begin{aligned}
\operatorname{Re}\left\langle\frac{\Delta_{r,k}f}{|x'|_k^{\frac{\alpha-4}{2}}},
\frac{\partial_{r'}f}{|x'|_k^{\frac{\alpha-2}{2}}}\right\rangle
&=\frac12\int_{\mathbb R^n}\frac{x'}{|x'|_k^{\alpha-2}}\cdot\nabla_k|\partial_{r'}f|^2\,dx
+(k-1)\left\|\frac{\partial_{r'}f}{|x'|_k^{\frac{\alpha-2}{2}}}\right\|_{L^2(\mathbb{R}^n)}^2\\
&=\Big(k-1-\frac{k-\alpha+2}{2}\Big)
\left\|\frac{\partial_{r'}f}{|x'|_k^{\frac{\alpha-2}{2}}}\right\|_{L^2(\mathbb{R}^n)}^2
=\frac{k+\alpha-4}{2}\left\|\frac{\partial_{r'}f}{|x'|_k^{\frac{\alpha-2}{2}}}\right\|_{L^2(\mathbb{R}^n)}^2 .
\end{aligned}
\end{equation}
Expanding the square and using \eqref{cor13-2}, we get
\begin{equation}\label{cor13-3}
\left\|\frac{\Delta_{r,k}f}{|x'|_k^{\frac{\alpha-4}{2}}}\right\|_{L^2(\mathbb{R}^n)}^2
=\left(\frac{k+\alpha-4}{2}\right)^2
\left\|\frac{\partial_{r'}f}{|x'|_k^{\frac{\alpha-2}{2}}}\right\|_{L^2(\mathbb{R}^n)}^2
+\left\|\frac{\Delta_{r,k}f}{|x'|_k^{\frac{\alpha-4}{2}}}
-\frac{k+\alpha-4}{2}\frac{\partial_{r'}f}{|x'|_k^{\frac{\alpha-2}{2}}}\right\|_{L^2(\mathbb{R}^n)}^2 .
\end{equation}
In the same way, \eqref{cor13-1} gives
\begin{equation}\label{cor13-4}
\left\|\frac{\partial_{r'}f}{|x'|_k^{\frac{\alpha-2}{2}}}\right\|_{L^2(\mathbb{R}^n)}^2
=\left(\frac{k-\alpha}{2}\right)^2\left\|\frac{f}{|x'|_k^{\frac{\alpha}{2}}}\right\|_{L^2(\mathbb{R}^n)}^2
+\left\|\frac{\partial_{r'}f}{|x'|_k^{\frac{\alpha-2}{2}}}
+\frac{k-\alpha}{2}\frac{f}{|x'|_k^{\frac{\alpha}{2}}}\right\|_{L^2(\mathbb{R}^n)}^2 .
\end{equation}

Inserting \eqref{cor13-4} into \eqref{cor13-3}, we obtain
\eqref{improved-id}. Dropping the two nonnegative terms gives
\eqref{improved-ineq}.

To prove sharpness, let $r=|x'|_k$. Choose nonzero functions
$\chi\in C_0^\infty(\mathbb R)$ and
$\psi\in C_0^\infty(\mathbb R^{n-k})$
(omit $\psi$ when $k=n$), and set
\[
f_L(x',x'')=
r^{\frac{\alpha-k}{2}}
\chi\left(\frac{\log r}{L}\right)\psi(x''),
\qquad L>1.
\]
Then, using polar coordinates in $x'$ and the change of
variables $t=(\log r)/L$, we obtain
\[
\begin{aligned}
&\frac{\left\|\dfrac{\Delta_{r,k}f_L}
{|x'|_k^{\frac{\alpha-4}{2}}}\right\|_2^2}
{\left\|\dfrac{f_L}{|x'|_k^{\frac{\alpha}{2}}}
\right\|_2^2}\\
&=
\frac{\displaystyle\int_{\mathbb R}
\left|
\frac{(\alpha-k)(k+\alpha-4)}{4}\chi(t)
+\frac{\alpha-2}{L}\chi'(t)
+\frac{1}{L^2}\chi''(t)
\right|^2\,dt}
{\displaystyle\int_{\mathbb R}|\chi(t)|^2\,dt}\\
&\longrightarrow
\left(\frac{(k+\alpha-4)(k-\alpha)}{4}\right)^2
\qquad\text{as }L\to\infty.
\end{aligned}
\]
Thus the constant in \eqref{improved-ineq} is sharp.
\end{proof}

\begin{proof}[Proof of Theorem \ref{Th3.2}] First, integration by parts in the $x^{\prime}$-variables gives
\begin{equation}
    \label{2.21a}
\begin{aligned}
\operatorname{Re}\left\langle\frac{1}{\left|x^{\prime}\right|_k^{\frac{\alpha-2}{2}}}\partial_{r'}f, \frac{f}{\left|x^{\prime}\right|_k^{\frac{\alpha}{2}}}\right\rangle & =\operatorname{Re} \int_{\mathbb{R}^n} \frac{\partial_{r'} f \bar{f}}{\left|x^{\prime}\right|_k^{\alpha-1}} d x=-\frac{k-\alpha}{2}\left\|\frac{f}{\left|x^{\prime}\right|_k^{\frac{\alpha}{2}}}\right\|_{L^2(\mathbb{R}^n)}^2.
\end{aligned}
\end{equation}
Consequently,
\begin{equation}
    \label{2.21b}
\begin{aligned}
 \left\|\frac{1}{\left|x^{\prime}\right|_k^{\frac{\alpha-2}{2}}}\partial_{r'} f+\frac{k-\alpha}{2} \frac{f}{\left|x^{\prime}\right|_k^{\frac{\alpha}{2}}}\right\|_{L^2(\mathbb{R}^n)}^2 =\left\|\frac{1}{\left|x^{\prime}\right|_k^{\frac{\alpha-2}{2}}}\partial_{r'} f\right\|_{L^2(\mathbb{R}^n)}^2-\left(\frac{k-\alpha}{2}\right)^2\left\|\frac{f}{\left|x^{\prime}\right|_k^{\frac{\alpha}{2}}}\right\|_{L^2(\mathbb{R}^n)}^2.
\end{aligned}
\end{equation}
A further integration by parts yields
\begin{equation}
    \label{2.21c}
\begin{aligned}
& \operatorname{Re}\left\langle\frac{1}{\left|x^{\prime}\right|_k^{\frac{\alpha-4}{2}}}\Delta_{r,k}f, \frac{f}{\left|x^{\prime}\right|_k^{\frac{\alpha}{2}}}\right\rangle =-\left\|\frac{1}{\left|x^{\prime}\right|_k^{\frac{\alpha-2}{2}}}\partial_{r'} f\right\|_{L^2(\mathbb{R}^n)}^2-\frac{(\alpha-2)(k-\alpha)}{2}\left\|\frac{f}{\left|x^{\prime}\right|_k^{\frac{\alpha}{2}}}\right\|_{L^2(\mathbb{R}^n)}^2.
\end{aligned}
\end{equation}
Combining \eqref{2.21a} and \eqref{2.21c}, we obtain
\begin{equation}
    \label{2.21d}
\begin{aligned}
& \operatorname{Re}\left\langle\frac{1}{\left|x^{\prime}\right|_k^{\frac{\alpha-4}{2}}}\Delta_{r,k}f-\frac{\alpha-4}{2} \frac{1}{\left|x^{\prime}\right|_k^{\frac{\alpha-2}{2}}}\partial_{r'} f, \frac{f}{\left|x^{\prime}\right|_k^{\frac{\alpha}{2}}}\right\rangle \\
&=-\left\|\frac{1}{\left|x^{\prime}\right|_k^{\frac{\alpha-2}{2}}}\partial_{r'}f\right\|_{L^2(\mathbb{R}^n)}^2-\frac{\alpha(k-\alpha)}{4}\left\|\frac{f}{\left|x^{\prime}\right|_k^{\frac{\alpha}{2}}}\right\|_{L^2(\mathbb{R}^n)}^2 \\&=
-\left\|\frac{1}{\left|x^{\prime}\right|_k^{\frac{\alpha-2}{2}}}\partial_{r'} f+\frac{k-\alpha}{2} \frac{f}{\left|x^{\prime}\right|_k^{\frac{\alpha}{2}}}\right\|_{L^2(\mathbb{R}^n)}^2-\frac{k(k-\alpha)}{4}\left\|\frac{f}{\left|x^{\prime}\right|_k^{\frac{\alpha}{2}}}\right\|_{L^2(\mathbb{R}^n)}^2,
\end{aligned}
\end{equation}
where we have used \eqref{2.21b} in the last line.

Expanding the square
$$
\begin{aligned}
& \left\| \frac{1}{\left|x^{\prime}\right|_k^{\frac{\alpha-4}{2}}}\Delta_{r,k}f-\frac{\alpha-4}{2} \frac{1}{\left|x^{\prime}\right|_k^{\frac{\alpha-2}{2}}}\partial_{r'}f+\frac{k(k-\alpha)}{4} \frac{f}{\left|x^{\prime}\right|_k^{\frac{\alpha}{2}}} \right\|_{L^2(\mathbb{R}^n)}^2
\end{aligned}
$$
and using \eqref{2.21d}, we obtain
\begin{equation}\label{2.21e}
\begin{aligned}
\left(\frac{k(k-\alpha)}{4}\right)^2\left\|\frac{f}{\left|x^{\prime}\right|_k^{\frac{\alpha}{2}}}\right\|_{L^2(\mathbb{R}^n)}^2= & \left\| \frac{1}{\left|x^{\prime}\right|_k^{\frac{\alpha-4}{2}}}\Delta_{r,k}f-\frac{\alpha-4}{2} \frac{1}{\left|x^{\prime}\right|_k^{\frac{\alpha-2}{2}}}\partial_{r'} f \right\|_{L^2(\mathbb{R}^n)}^2 \\
&-\left\| \frac{1}{\left|x^{\prime}\right|_k^{\frac{\alpha-4}{2}}}\Delta_{r,k}f -\frac{\alpha-4}{2} \frac{1}{\left|x^{\prime}\right|_k^{\frac{\alpha-2}{2}}}\partial_{r'} f+\frac{k(k-\alpha)}{4} \frac{f}{\left|x^{\prime}\right|_k^{\frac{\alpha}{2}}} \right\|_{L^2(\mathbb{R}^n)}^2 \\
& -\frac{k(k-\alpha)}{2}\left\|\frac{1}{\left|x^{\prime}\right|_k^{\frac{\alpha-2}{2}}}\partial_{r'}f+\frac{k-\alpha}{2} \frac{f}{\left|x^{\prime}\right|_k^{\frac{\alpha}{2}}}\right\|_{L^2(\mathbb{R}^n)}^2.
\end{aligned}
\end{equation}
We next calculate the scalar product using integration by parts as follows
\begin{equation}\label{2.21f}
\begin{aligned}
& \operatorname{Re}\left\langle\frac{1}{\left|x^{\prime}\right|_k^{\frac{\alpha-4}{2}}}\Delta_{r,k}f, 
\frac{1}{\left|x^{\prime}\right|_k^{\frac{\alpha-2}{2}}}\partial_{r'} f\right\rangle =\frac{k+\alpha-4}{2}\left\|\frac{1}{\left|x^{\prime}\right|_k^{\frac{\alpha-2}{2}}}\partial_{r'}f\right\|_{L^2(\mathbb{R}^n)}^2
\end{aligned}
\end{equation}
Moreover, \eqref{2.21a} implies
\begin{equation}\label{2.21g}
\operatorname{Re}\left\langle\frac{f}{\left|x^{\prime}\right|_k^{\frac{\alpha}{2}}}, \frac{1}{\left|x^{\prime}\right|_k^{\frac{\alpha-2}{2}}}\partial_{r'}f+\frac{k-\alpha}{2} \frac{f}{\left|x^{\prime}\right|_k^{\frac{\alpha}{2}}}\right\rangle=0,
\end{equation}
while \eqref{2.21b} gives
\begin{equation}\label{2.21h}
\begin{aligned}
& \operatorname{Re}\left\langle\frac{1}{\left|x^{\prime}\right|_k^{\frac{\alpha-2}{2}}}\partial_{r'}f,\frac{1}{\left|x^{\prime}\right|_k^{\frac{\alpha-2}{2}}}\partial_{r'} f+\frac{k-\alpha}{2} \frac{f}{\left|x^{\prime}\right|_k^{\frac{\alpha}{2}}}\right\rangle =\left\|\frac{1}{\left|x^{\prime}\right|_k^{\frac{\alpha-2}{2}}}\partial_{r'} f+\frac{k-\alpha}{2} \frac{f}{\left|x^{\prime}\right|_k^{\frac{\alpha}{2}}}\right\|_{L^2(\mathbb{R}^n)}^2.
\end{aligned}
\end{equation}
Combining \eqref{2.21b}, \eqref{2.21c}, and \eqref{2.21f}, we obtain
\begin{equation}\label{2.21i}
\begin{gathered}
\operatorname{Re}\left\langle\frac{1}{\left|x^{\prime}\right|_k^{\frac{\alpha-4}{2}}}\Delta_{r,k}f, \frac{1}{\left|x^{\prime}\right|_k^{\frac{\alpha-2}{2}}}\partial_{r'} f+\frac{k-\alpha}{2} \frac{f}{\left|x^{\prime}\right|_k^{\frac{\alpha}{2}}}\right\rangle
=(\alpha-2)\left\|\frac{1}{\left|x^{\prime}\right|_k^{\frac{\alpha-2}{2}}}\partial_{r'}f+\frac{k-\alpha}{2} \frac{f}{\left|x^{\prime}\right|_k^{\frac{\alpha}{2}}}\right\|_{L^2(\mathbb{R}^n)}^2.
\end{gathered}
\end{equation}
It follows from \eqref{2.21g}-\eqref{2.21i} that
\begin{equation}\label{2.21j}
\begin{aligned}
& \operatorname{Re}\left\langle\frac{1}{\left|x^{\prime}\right|_k^{\frac{\alpha-4}{2}}}\Delta_{r,k}f-\frac{\alpha-4}{2} \frac{1}{\left|x^{\prime}\right|_k^{\frac{\alpha-2}{2}}}\partial_{r'} f+\frac{k(k-\alpha)}{4} \frac{f}{\left|x^{\prime}\right|_k^{\frac{\alpha}{2}}}, \frac{1}{\left|x^{\prime}\right|_k^{\frac{\alpha-2}{2}}}\partial_{r'}f+\frac{k-\alpha}{2} \frac{f}{\left|x^{\prime}\right|_k^{\frac{\alpha}{2}}}\right\rangle \\
& =\frac{\alpha}{2}\left\|\frac{1}{\left|x^{\prime}\right|_k^{\frac{\alpha-2}{2}}}\partial_{r'}f+\frac{k-\alpha}{2} \frac{f}{\left|x^{\prime}\right|_k^{\frac{\alpha}{2}}}\right\|_{L^2(\mathbb{R}^n)}^2.
\end{aligned}
\end{equation}
Expanding the corresponding square gives
\begin{equation}\label{2.21k}
\begin{aligned}
& \left\|\frac{1}{\left|x^{\prime}\right|_k^{\frac{\alpha-2}{2}}}\partial_{r'}f+\frac{k-\alpha}{2} \frac{f}{\left|x^{\prime}\right|_k^{\frac{\alpha}{2}}}\right\|_{L^2(\mathbb{R}^n)}^2 \\
& =\frac{4}{\alpha^2} \left\| \frac{1}{\left|x^{\prime}\right|_k^{\frac{\alpha-4}{2}}}\Delta_{r,k}f -\frac{\alpha-4}{2} \frac{1}{\left|x^{\prime}\right|_k^{\frac{\alpha-2}{2}}}\partial_{r'}f+\frac{k(k-\alpha)}{4} \frac{f}{\left|x^{\prime}\right|_k^{\frac{\alpha}{2}}} \right\|_{L^2(\mathbb{R}^n)}^2 \\
& \quad-\frac{4}{\alpha^2} \left\| \frac{1}{\left|x^{\prime}\right|_k^{\frac{\alpha-4}{2}}}\Delta_{r,k}f-(\alpha-2) \frac{1}{\left|x^{\prime}\right|_k^{\frac{\alpha-2}{2}}}\partial_{r'}f+\frac{(k-\alpha)^2}{4} \frac{f}{\left|x^{\prime}\right|_k^{\frac{\alpha}{2}}} \right\|_{L^2(\mathbb{R}^n)}^2.
\end{aligned}
\end{equation}
Substituting \eqref{2.21k} into \eqref{2.21e}, we find
\begin{multline}\label{2.21l}
\left(\frac{k(k-\alpha)}{4}\right)^2\left\|\frac{f}{\left|x^{\prime}\right|_k^{\frac{\alpha}{2}}}\right\|_{L^2(\mathbb{R}^n)}^2=  \left\| \frac{1}{\left|x^{\prime}\right|_k^{\frac{\alpha-4}{2}}}\Delta_{r,k}f -\frac{\alpha-4}{2} \frac{1}{\left|x^{\prime}\right|_k^{\frac{\alpha-2}{2}}}\partial_{r'} f \right\|_{L^2(\mathbb{R}^n)}^2 \\
-\left(1+\frac{2 k(k-\alpha)}{\alpha^2}\right) \left\| \frac{1}{\left|x^{\prime}\right|_k^{\frac{\alpha-4}{2}}}\Delta_{r,k}f-\frac{\alpha-4}{2} \frac{1}{\left|x^{\prime}\right|_k^{\frac{\alpha-2}{2}}}\partial_{r'}f+\frac{k(k-\alpha)}{4} \frac{f}{\left|x^{\prime}\right|_k^{\frac{\alpha}{2}}} \right\|_{L^2(\mathbb{R}^n)}^{2} \\
 +\frac{2 k(k-\alpha)}{\alpha^2} \left\| \frac{1}{\left|x^{\prime}\right|_k^{\frac{\alpha-4}{2}}}\Delta_{r,k}f-(\alpha-2) \frac{1}{\left|x^{\prime}\right|_k^{\frac{\alpha-2}{2}}}\partial_{r'}f+\frac{(k-\alpha)^2}{4} \frac{f}{\left|x^{\prime}\right|_k^{\frac{\alpha}{2}}} \right\|_{L^2(\mathbb{R}^n)}^2.
\end{multline}
Finally, by \eqref{2.21f},
\begin{equation}\label{2.21m}
\begin{aligned}
&\left\| \frac{1}{\left|x^{\prime}\right|_k^{\frac{\alpha-4}{2}}}\Delta_{r,k}f -\frac{\alpha-4}{2} \frac{1}{\left|x^{\prime}\right|_k^{\frac{\alpha-2}{2}}}\partial_{r'} f \right\|_{L^2(\mathbb{R}^n)}^2 
=  \left\| \frac{1}{\left|x^{\prime}\right|_k^{\frac{\alpha-4}{2}}}\Delta_{r,k}f\right\|_{L^2(\mathbb{R}^n)}^2 \\
&-\frac{(\alpha-4)(2 k+\alpha-4)}{4}\left\|\frac{1}{\left|x^{\prime}\right|_k^{\frac{\alpha-2}{2}}}\partial_{r'}f\right\|_{L^2(\mathbb{R}^n)}^2.
\end{aligned}
\end{equation}
Substituting \eqref{2.21m} into \eqref{2.21l} proves the claimed identity.
\end{proof}
As preparation for the proof of Theorem \ref{Th3.3}, we introduce the weighted cylindrical version of \cite[Theorem 1.2]{STH2017}.
\begin{lem} \label{Th3.4}
Let $1\leq k\leq n$ and $\alpha\in\mathbb R$. Then the following identity
\begin{equation}\label{53}
\begin{aligned}
&\left\|\frac{\Delta_{x'}f}{|x'|_{k}^{\alpha}}\right\|_{L^2\left(\mathbb{R}^n\right)}^2=  \left\|\frac{\Delta_{r,k}f}{|x'|_{k}^{\alpha}}\right\|_{L^2\left(\mathbb{R}^n\right)}^2+\left\|\sum_{j=1}^k \frac{1}{|x'|_{k}^{\alpha}}L_j^2 f\right\|_{L^2\left(\mathbb{R}^n\right)}^2 \\
&\quad +\frac{(k-2)^2-4(\alpha+1)^2}{2} \sum_{j=1}^k\left\|\frac{1}{|x'|_{k}^{\alpha+1}} L_j f\right\|_{L^2\left(\mathbb{R}^n\right)}^2\\
&\quad+2 \sum_{j=1}^k\left\|{\partial_{r'}}
\left(\frac{L_jf}{|x'|_{k}^{\alpha}}\right)+\frac{k-2}{2} \frac{L_j f}{|x'|_{k}^{\alpha+1}}\right\|_{L^2\left(\mathbb{R}^n\right)}^2
\end{aligned}
\end{equation}
holds for all $f \in C_0^{\infty}(\mathbb{R}^n \setminus \{x'=0\})$.
\end{lem}
\begin{proof}[Proof of {Lemma} \ref{Th3.4}]
Since
\[
\Delta_{x'}f={\Delta_{r,k}f}+\sum_{j=1}^kL_j^2f,
\]
we have
\[
\frac{\Delta_{x'}f}{|x'|_k^\alpha}
=\frac{\Delta_{r,k}f}{|x'|_k^\alpha}
+\sum_{j=1}^k\frac{L_j^2f}{|x'|_k^\alpha}.
\]
All weights are smooth on the support of $f$, so no restriction relating $k$ and $\alpha$ is needed. Then we expand the {square} as
\begin{equation}\label{54}
\begin{aligned}
\left\|\frac{\Delta_{x'}f}{|x'|_{k}^{\alpha}}\right\|_{L^2\left(\mathbb{R}^n\right)}^2
&=\left\|\frac{1}{|x'|_k^\alpha}{\partial_{r'}^2 f}
+\frac{k-1}{|x'|_k^{\alpha+1}}{\partial_{r'} f}\right\|_{L^2\left(\mathbb{R}^n\right)}^2
+\left\|\sum_{j=1}^k \frac{1}{|x'|_{k}^{\alpha}}L_j^2 f\right\|_{L^2\left(\mathbb{R}^n\right)}^2 
\\
&+2 \operatorname{Re}\left\langle
\frac{1}{|x'|_k^\alpha}{\partial_{r'}^2 f}
+\frac{k-1}{|x'|_k^{\alpha+1}}{\partial_{r'} f},\,
\sum_{j=1}^k \frac{1}{|x'|_{k}^{\alpha}}L_j^2 f
\right\rangle .
\end{aligned}
\end{equation}
We now focus on the last scalar product. For convenience, define
$$
g={\Delta_{r,k}f} \quad \text { and } \quad G=\frac{g}{|x'|_{k}^{\alpha}},
$$
$$
h_j=L_j f \text { and } H_{j}=\frac{h_{j}}{|x'|_{k}^{\alpha}}.
$$
Applying integration by parts,  we obtain
$$
\left\langle G,  L_j H_j\right\rangle=-\left\langle L_j G,  H_j\right\rangle+(k-1)\left\langle G, \frac{x'_j}{|x'|_{k}^2} H_j\right\rangle 
$$
which immediately gives
\begin{equation}\label{55}
\left\langle G,  \sum_{j=1}^k \frac{L_j^2f}{|x'|_{k}^{\alpha}}\right\rangle=-\sum_{j=1}^k\left\langle L_j G, H_j\right\rangle    
\end{equation}
since $\sum_{j=1}^k x'_j L_j=0$.

Next, we use the commutation properties of the operators $L_j$:
$$
L_j {\partial_{r'}}=\left({\partial_{r'}}+\frac{1}{|x'|_{k}}\right) L_j, \quad L_j\left(|x'|_{k}^\lambda u\right)=|x'|_{k}^\lambda L_j u.
$$
Using these, we compute
$$
\begin{aligned}
&L_j g =L_j\left(|x'|_{k}^{-k+1} {\partial_{r'}}\left(|x'|_{k}^{k-1} {\partial_{r'} f}\right)\right)=|x'|_{k}^{-k+1} L_j {\partial_{r'}}\left(|x'|_{k}^{k-1}{\partial_{r'} f}\right) \\
& =|x'|_{k}^{-k+1}\left({\partial_{r'}}+\frac{1}{|x'|_{k}}\right) L_j\left(|x'|_{k}^{k-1} {\partial_{r'} f}\right)=|x'|_{k}^{-k+1}\left({\partial_{r'}}+\frac{1}{|x'|_{k}}\right)|x'|_{k}^{k-1} L_j {\partial_{r'} f} \\
& =|x'|_{k}^{-k+1}\left({\partial_{r'}}+\frac{1}{|x'|_{k}}\right)|x'|_{k}^{k-1}\left({\partial_{r'}}+\frac{1}{|x'|_{k}}\right) h_j={\partial_{r'}^2} h_j+\frac{k+1}{|x'|_{k}}{\partial_{r'}} h_j+\frac{k-1}{|x'|_{k}^2} h_j.
\end{aligned}
$$
So, we have
$$
\begin{aligned}
L_j G&=|x'|^{-\alpha}_{k}L_jg=|x'|^{-\alpha}_{k}\left({\partial_{r'}^2} h_j+\frac{k+1}{|x'|_{k}}{\partial_{r'}} h_j+\frac{k-1}{|x'|_{k}^2} h_j\right)\\
&={\partial_{r'}^2}H_{j}+\frac{k+1+2\alpha}{|x'|_{k}}{\partial_{r'}}H_j+\frac{\alpha^2+\alpha k+k-1}{|x'|_{k}^2}H_{j}.
\end{aligned}
$$
Substituting this into \eqref{55} and applying the Hardy identity \eqref{3.2} with $\beta=2$
and $H_j\in C_0^\infty(\mathbb R^n\setminus\{x'=0\})$ in place of $f$, we obtain for the real part
\begin{equation}\label{56}
\begin{aligned}
&-\operatorname{Re} \sum_{j=1}^k\left\langle L_j G, H_j\right\rangle
=
-\sum_{j=1}^k
\operatorname{Re}
\Biggl(
\left\langle
{\partial_{r'}^2}H_j,
H_j
\right\rangle
+(k+1+2\alpha)
\left\langle
\frac{1}{|x'|_{k}}
{\partial_{r'}}H_j,
H_j
\right\rangle
\\
&
+(\alpha^2+\alpha k+k-1)
\left\|
\frac{H_j}{|x'|_{k}}
\right\|_{L^2(\mathbb{R}^n)}^2
\Biggr) =\sum_{j=1}^k\Biggl(\left(\frac{(k-2)^2}{4}-(\alpha+1)^2\right)\left\|\frac{H_j}{|x'|_{k}}\right\|_{L^2\left(\mathbb{R}^n\right)}^2 \\
&
+\left\|
{\partial_{r'}}H_j+\frac{k-2}{2}\frac{H_j}{|x'|_{k}}\right\|_{L^2\left(\mathbb{R}^n\right)}^2\Biggr).
\end{aligned}
\end{equation}
Finally, combining \eqref{54}, \eqref{55} and \eqref{56}, we obtain the desired equality \eqref{53}.
\end{proof}
\begin{proof}[Proof of Theorem \ref{Th3.3}]
From {Lemma} \ref{Th3.4}, we have
\begin{equation*}
\begin{aligned}
&\left\|\frac{\Delta_{x'}f}{|x'|_{k}^{\alpha}}\right\|_{L^2\left(\mathbb{R}^n\right)}^2=  \left\|\frac{\Delta_{r,k}f}{|x'|_{k}^{\alpha}}\right\|_{L^2\left(\mathbb{R}^n\right)}^2+\left\|\sum_{j=1}^k \frac{1}{|x'|_{k}^{\alpha}}L_j^2 f\right\|_{L^2\left(\mathbb{R}^n\right)}^2 \\
&\quad +\frac{(k-2)^2-4(\alpha+1)^2}{2} \sum_{j=1}^k\left\|\frac{1}{|x'|_{k}^{\alpha+1}} L_j f\right\|_{L^2\left(\mathbb{R}^n\right)}^2\\
&\quad+2 \sum_{j=1}^k\left\|{\partial_{r'}}
\left(\frac{L_jf}{|x'|_{k}^{\alpha}}\right)+\frac{k-2}{2} \frac{L_j f}{|x'|_{k}^{\alpha+1}}\right\|_{L^2\left(\mathbb{R}^n\right)}^2.
\end{aligned}
\end{equation*}
Using the commutation relation
$$
L_j{\partial_{r'}}=\left({\partial_{r'}}+\frac{1}{\left|x^{\prime}\right|_k}\right) L_j
$$
and the identity
$$
L_j\left(\left|x^{\prime}\right|_k^\lambda u\right)=\left|x^{\prime}\right|_k^\lambda L_j u,
$$
{we obtain, with $F=|x'|_k^{-\alpha}f$,
\[
\partial_{r'}\left(\frac{L_jf}{|x'|_{k}^{\alpha}}\right)
=\partial_{r'}L_jF
=L_j\partial_{r'}F-\frac{1}{|x'|_k}L_jF
=L_j\left(\frac{\partial_{r'}f}{|x'|_k^{\alpha}}-(\alpha+1)\frac{f}{|x'|_k^{\alpha+1}}\right).
\]
Therefore the last term can be rewritten as follows:
\begin{multline*}
\sum_{j=1}^{k}\left\|{\partial_{r'}}\left(
\frac{L_jf}{|x'|_{k}^{\alpha}}\right)+\frac{k-2}{2} \frac{L_j f}{|x'|_{k}^{\alpha+1}}\right\|_{L^2\left(\mathbb{R}^n\right)}^2\\=\sum_{j=1}^{k}\left\|L_{j}\left(\frac{\partial_{r'} f}{|x'|_{k}^{\alpha}}+\left(\frac{k-4}{2}-\alpha\right)\frac{f}{|x'|_{k}^{\alpha+1}}\right)\right\|_{L^2\left(\mathbb{R}^n\right)}^2.
\end{multline*}
For simplicity, we denote
$$
f_{*}=\frac{{\partial_{r'} f}}{|x'|^{\alpha}_k}+\left(\frac{k-4}{2}-\alpha\right)\frac{f}{|x'|_{k}^{\alpha+1}}.
$$}
Since
$$
\sum_{j=1}^k L_j^2=\frac{1}{\left|x^{\prime}\right|_k^2} \Delta_{\mathbb{S}^{k-1}},
$$
integration by parts on $\mathbb{S}^{k-1}$ gives
$$
\left\langle-\sum_{j=1}^k L_j^2 f_*, f_*\right\rangle=\sum_{j=1}^k\left\|L_j f_*\right\|_{L^2(\mathbb{R}^n)}^2 \geq 0 .
$$
Therefore, the last term can be written as
$$
2\left\langle-\sum_{j=1}^k L_j^2 f_*, f_*\right\rangle .
$$
Substituting this into \eqref{53}, we obtain \eqref{thm}.
\end{proof}

\begin{proof}[Proof of Proposition \ref{spec}]
Let \(x'=r\omega\), where \(r=|x'|_k>0\) and
\(\omega\in\mathbb S^{k-1}\). Recall that
\[
\Delta_{\mathbb S^{k-1}}
=
r^2\sum_{j=1}^k L_j^2 .
\]
First, we have
\[
\begin{aligned}
\left\|
\sum_{j=1}^k
\frac1{|x'|_k^\alpha}L_j^2f
\right\|_{L^2(\mathbb{R}^n)}^2
&=
\left\|
\frac1{r^{\alpha+2}}
\Delta_{\mathbb S^{k-1}}f
\right\|_{L^2(\mathbb{R}^n)}^2 =
\sum_{m=1}^{\infty}
\mu_m^2
\left\|
\frac{P_mf}{r^{\alpha+2}}
\right\|_{L^2(\mathbb{R}^n)}^2 .
\end{aligned}
\]
Here we used
\[
\Delta_{\mathbb S^{k-1}}P_mf=-\mu_mP_mf,
\qquad
\mu_m=m(m+k-2),
\]
and the orthogonality of the projections \(P_m\). This proves the first identity.

For the second identity, integration by parts on the sphere gives
\[
\sum_{j=1}^k
\left\|
\frac{L_jf}{r^{\alpha+1}}
\right\|_{L^2(\mathbb{R}^n)}^2
=
-\left\langle
f,
\frac1{r^{2\alpha+2}}
\sum_{j=1}^kL_j^2f
\right\rangle .
\]
Since
\[
\sum_{j=1}^kL_j^2f
=
\frac1{r^2}\Delta_{\mathbb S^{k-1}}f,
\]
we get
\[
\begin{aligned}
\sum_{j=1}^k
\left\|
\frac{L_jf}{r^{\alpha+1}}
\right\|_{L^2(\mathbb{R}^n)}^2
&=
-\left\langle
f,
\frac1{r^{2\alpha+4}}
\Delta_{\mathbb S^{k-1}}f
\right\rangle =
\sum_{m=1}^{\infty}
\mu_m
\left\|
\frac{P_mf}{r^{\alpha+2}}
\right\|_{L^2(\mathbb{R}^n)}^2 .
\end{aligned}
\]
This proves the proposition.
\end{proof}

\begin{proof}[Proof of Corollary \ref{cor}]
Using Proposition \ref{spec}, we combine the second and third terms on the right-hand side of \eqref{thm}. Namely,
\[
\begin{aligned}
&\left\|
\sum_{j=1}^k
\frac1{|x'|_k^\alpha}L_j^2f
\right\|_{L^2(\mathbb{R}^n)}^2
+
\frac{(k-2)^2-4(\alpha+1)^2}2
\sum_{j=1}^k
\left\|
\frac{L_jf}{|x'|_k^{\alpha+1}}
\right\|_{L^2(\mathbb{R}^n)}^2
\\
&=
\sum_{m=1}^\infty
\mu_m^2
\left\|
\frac{P_mf}{|x'|_k^{\alpha+2}}
\right\|_{L^2(\mathbb{R}^n)}^2
+
\frac{(k-2)^2-4(\alpha+1)^2}2
\sum_{m=1}^\infty
\mu_m
\left\|
\frac{P_mf}{|x'|_k^{\alpha+2}}
\right\|_{L^2(\mathbb{R}^n)}^2
\\
&=
\sum_{m=1}^\infty
\mu_m
\left(
\mu_m+\frac{(k-2)^2-4(\alpha+1)^2}2
\right)
\left\|
\frac{P_mf}{|x'|_k^{\alpha+2}}
\right\|_{L^2(\mathbb{R}^n)}^2,
\end{aligned}
\]
where
\[
\mu_m=m(m+k-2).
\]
Since $\mu_m>0$ for $m\geq1$, the sign of each coefficient
is determined by the factor in parentheses. This factor is
smallest at $\mu_1=k-1$. More explicitly,
\[
2\mu_1+(k-2)^2-4(\alpha+1)^2
=2(k-1)+(k-2)^2-4(\alpha+1)^2
=(k-1)^2+1-4(\alpha+1)^2.
\]
Thus all coefficients in the above sum are nonnegative if and only if
\[
(k-1)^2+1\geq4(\alpha+1)^2.
\]
Moreover,
\[
2\left\langle
-\sum_{j=1}^kL_j^2f_*,
f_*
\right\rangle
=
2\sum_{j=1}^k\|L_jf_*\|_{L^2(\mathbb{R}^n)}^2
\ge0.
\]
Therefore, all the remaining terms on the right-hand side of \eqref{thm}, apart from the first radial term, give a nonnegative contribution. Dropping these nonnegative terms from \eqref{thm}, we obtain
\[
\left\| \frac{\Delta_{x'}f}{|x'|_{k}^\alpha} \right\|_{L^2\left(\mathbb{R}^n\right)}^2
\ge
\left\|
\frac{\Delta_{r,k}f}{|x'|^{\alpha}_{k}}
\right\|_{L^2\left(\mathbb{R}^n\right)}^2.
\]
This proves the corollary.
\end{proof}

\begin{proof}[Proof of Theorem \ref{thm:cyl_rellich}] 
By a direct expansion we obtain
\begin{equation}\label{expansion_cyl_xnabla}
\begin{split}
&\int_{B'(0,R)} 
V(|x'|_k)\left|\Delta_{r,k}f
\right|^2 dx =
\int_{B'(0,R)}  
V(|x'|_k)\left|
{\partial_{r'}}
\left({\partial_{r'}f}\right)
\right|^2 dx  \\
&\quad +(k-1)^2\int_{B'(0,R)}
\frac{V(|x'|_k)}{|x'|_k^{2}}
\left|{\partial_{r'}f}\right|^2 dx+2(k-1)\operatorname{Re}
\int_{B'(0,R)}
\frac{V(|x'|_k)}{|x'|_k}
{\partial_{r'}f}
\overline{
{\partial_{r'}}
\left({\partial_{r'}f}\right)
}
dx .
\end{split}
\end{equation}

We next evaluate the mixed term
\[
2\operatorname{Re}\left(
{\partial_{r'}f}
\overline{
{\partial_{r'}}
\left(
{\partial_{r'}f}
\right)
}
\right)
=
{\partial_{r'}}
\left(
\left|
{\partial_{r'}f}
\right|^2
\right).
\]

Hence the mixed term equals
\begin{align*}
&(k-1)
\int_{B'(0,R)}
\frac{V(|x'|_k)}{|x'|_k}
{\partial_{r'}}
\left(
\left|
{\partial_{r'}f}
\right|^2
\right)
dx=
(k-1)
\int_{B'(0,R)}
V(|x'|_k)\frac{x'}{|x'|_k^{2}}
\cdot
\nabla_k
\left(
\left|
{\partial_{r'}f}
\right|^2
\right)
dx .
\end{align*}

{Applying the divergence theorem together with the identity
\[
\operatorname{div}_k
\left(
V(|x'|_k)\,\frac{x'}{|x'|_k^{2}}
\right)
=
\frac{V'(|x'|_k)}{|x'|_k}+\frac{(k-2)\,V(|x'|_k)}{|x'|_k^{2}},
\]
we obtain}
\begin{equation}\label{mixed_term_cyl_xnabla}
\begin{aligned}
& (k-1)
\int_{B'(0,R)}
V(|x'|_k)\frac{x'}{|x'|_k^{2}}
\cdot
\nabla_k
\left(
\left|
{\partial_{r'}f}
\right|^2
\right)
dx  \\
&=
-(k-1)
\int_{B'(0,R)}
\left(
\frac{V'(|x'|_k)}{|x'|_k}
+
\frac{(k-2)V(|x'|_k)}{|x'|_k^{2}}
\right)
\left|
{\partial_{r'}f}
\right|^2
dx .
\end{aligned}
\end{equation}

Substituting \eqref{mixed_term_cyl_xnabla} into \eqref{expansion_cyl_xnabla} and collecting terms yields
\begin{equation}\label{identity_cyl_main_xnabla}
\begin{split}
&\int_{B'(0,R)} 
V(|x'|_k)\left|\Delta_{r,k}f
\right|^2 dx =
\int_{B'(0,R)}
V(|x'|_k)\left|
{\partial_{r'}}
\left({\partial_{r'}f}\right)
\right|^2 dx  \\
&\quad +(k-1)\int_{B'(0,R)}
\left[
\frac{V(|x'|_k)}{|x'|_k^2}
-\frac{V'(|x'|_k)}{|x'|_k}
\right]
\left|{\partial_{r'}f}\right|^2 dx .
\end{split}
\end{equation}
Since $\partial_{r'}f\in C_0^\infty(B'(0,R)\setminus\{x'=0\})$, the ground-state representation
\cite[Theorem~1.1]{DP21}, applied to $\partial_{r'}f$ in place of $f$, gives
\begin{equation}\label{bessel_identity_cyl_xnabla}
\begin{split}
\int_{B'(0,R)}V(|x'|_k)\left|\partial_{r'}\left(\partial_{r'}f\right)\right|^2 dx
&=\int_{B'(0,R)}W(|x'|_k)\left|\partial_{r'}f\right|^2 dx\\
&\quad+\int_{B'(0,R)}V(|x'|_k)\,\varphi_{V,W,R}^{2}
\left|\partial_{r'}\left(\frac{\partial_{r'}f}{\varphi_{V,W,R}}\right)\right|^2 dx .
\end{split}
\end{equation}

Combining \eqref{identity_cyl_main_xnabla} and \eqref{bessel_identity_cyl_xnabla} gives
\begin{equation*}
\begin{split}
&\int_{B'(0,R)} 
V(|x'|_k)\left|\Delta_{r,k}f
\right|^2 dx -
\int_{B'(0,R)}
W(|x'|_k)\left|{\partial_{r'}f}\right|^2 dx  \\
&-
(k-1)\int_{B'(0,R)}
\left[
\frac{V(|x'|_k)}{|x'|_k^2}
-\frac{V'(|x'|_k)}{|x'|_k}
\right]
\left|{\partial_{r'}f}\right|^2 dx  \\
&=
\int_{B'(0,R)}
V(|x'|_k)
\varphi_{V,W,R}^2
\left|
{\partial_{r'}}
\left(
\frac{{\partial_{r'}f}}{\varphi_{V,W,R}}
\right)
\right|^2
dx,
\end{split}
\end{equation*}
which completes the proof.
\end{proof}

We now prove Theorem~\ref{Unified Rellich identity}
and Corollary~\ref{cor:unified}. We first recall
the cylindrical counterpart of the weighted Hardy
identity in \cite[Theorem~1.3]{SY23}.
For functions supported away from the axis and the
boundary, the same calculation applies to arbitrary
$\alpha,b\in\mathbb R$.
 
\begin{lem}\label{Unified_Hardy}
Let $1\leq k\leq n$, $R>0$, $c>0$ and $\alpha,b\in\mathbb{R}$. Then {for every $f\in C_0^\infty(B'(0,R)\setminus\{x'=0\})$, we have}
\begin{multline}\label{unified-hardy-explicit}
\left(\frac{(b-1)c}{2}\right)^2
\left\|\frac{f}{|x'|_k^{\frac{\alpha}{2}}\left(1-\left(\frac{|x'|_k}{R}\right)^c\right)^{\frac b2}}\right\|_{L^2(B'(0,R))}^2\\
+\frac{(b-1)c\bigl(k-\alpha-(b-1)c\bigr)}{2}
\left\|\frac{f}{|x'|_k^{\frac{\alpha}{2}}\left(1-\left(\frac{|x'|_k}{R}\right)^c\right)^{\frac{b-1}{2}}}\right\|_{L^2(B'(0,R))}^2\\
+\left\|\frac{1}{|x'|_k^{\frac{\alpha-2}{2}}\left(1-\left(\frac{|x'|_k}{R}\right)^c\right)^{\frac{b-2}{2}}}\,
{\partial_{r'}f}
+\frac{(b-1)c}{2}\,\frac{f}{|x'|_k^{\frac{\alpha}{2}}\left(1-\left(\frac{|x'|_k}{R}\right)^c\right)^{\frac b2}}\right\|_{L^2(B'(0,R))}^2\\
=\left\|\frac{1}{|x'|_k^{\frac{\alpha-2}{2}}\left(1-\left(\frac{|x'|_k}{R}\right)^c\right)^{\frac{b-2}{2}}}\,
{\partial_{r'}f}\right\|_{L^2(B'(0,R))}^2.
\end{multline}
\end{lem}
 
\begin{proof}[Proof of Lemma~\ref{Unified_Hardy}]
We first compute the scalar product of the two functions in the third norm on
the left-hand side of \eqref{unified-hardy-explicit}. Since
$2\operatorname{Re}\left({\partial_{r'}f}\,\overline{f}\right)
={\partial_{r'}|f|^2}$ and $f$ has compact support in
$B'(0,R)\setminus\{x'=0\}$, integration by parts in the $x'$-variables gives
\begin{multline}\label{uh-scalar}
2\operatorname{Re}\left\langle
\frac{\partial_{r'}f}{|x'|_k^{\frac{\alpha-2}{2}}\left(1-\left(\frac{|x'|_k}{R}\right)^c\right)^{\frac{b-2}{2}}}\,,\,
\frac{f}{|x'|_k^{\frac{\alpha}{2}}\left(1-\left(\frac{|x'|_k}{R}\right)^c\right)^{\frac b2}}\right\rangle\\
=\int_{B'(0,R)}\frac{x'\cdot\nabla_k|f|^2}{|x'|_k^{\alpha}\left(1-\left(\frac{|x'|_k}{R}\right)^c\right)^{b-1}}\,dx
=-\int_{B'(0,R)}|f|^2\operatorname{div}_k\left(\frac{x'}{|x'|_k^{\alpha}
\left(1-\left(\frac{|x'|_k}{R}\right)^c\right)^{b-1}}\right)dx
\\
=-\bigl(k-\alpha-(b-1)c\bigr)
\left\|\frac{f}{|x'|_k^{\frac{\alpha}{2}}\left(1-\left(\frac{|x'|_k}{R}\right)^c\right)^{\frac{b-1}{2}}}\right\|_{L^2(B'(0,R))}^2\\
-(b-1)c\left\|\frac{f}{|x'|_k^{\frac{\alpha}{2}}\left(1-\left(\frac{|x'|_k}{R}\right)^c\right)^{\frac b2}}\right\|_{L^2(B'(0,R))}^2 .
\end{multline}
Expanding the square in the third norm on the left-hand side of
\eqref{unified-hardy-explicit} and substituting \eqref{uh-scalar}, we obtain
\eqref{unified-hardy-explicit}.
\end{proof}
 
\begin{proof}[Proof of Theorem~\ref{Unified Rellich identity}]
{We first} isolate the weighted norm of the second-order radial term. By
\eqref{cross-radial}, whose proof involves no restriction on $\alpha$, we have
\[
\operatorname{Re}\left\langle
\frac{\Delta_{r,k}f}{|x'|_k^{\frac{\alpha-4}{2}}},\,
\frac{\partial_{r'}f}{|x'|_k^{\frac{\alpha-2}{2}}}\,\right\rangle
=\frac{k+\alpha-4}{2}\left\|\frac{\partial_{r'}f}{|x'|_k^{\frac{\alpha-2}{2}}}\,
\right\|_{L^2(B'(0,R))}^2 .
\]
Expanding the corresponding square, we obtain
\begin{multline}\label{radial-square}
\left\|\frac{\Delta_{r,k}f}{|x'|_k^{\frac{\alpha-4}{2}}}\
-\frac{k+\alpha-4}{2}\,\frac{\partial_{r'}f}{|x'|_k^{\frac{\alpha-2}{2}}}\,
\right\|_{L^2(B'(0,R))}^2
=\left\|\frac{\Delta_{r,k}f}{|x'|_k^{\frac{\alpha-4}{2}}}\right\|_{L^2(B'(0,R))}^2\\
-\left(\frac{k+\alpha-4}{2}\right)^2\left\|\frac{\partial_{r'}f}{|x'|_k^{\frac{\alpha-2}{2}}}\,\right\|_{L^2(B'(0,R))}^2 .
\end{multline}
Moreover, writing
\begin{equation*}
\begin{aligned}
\frac{1}{|x'|_k^{\frac{\alpha-4}{2}}}{\partial_{r'}^2 f}
&=\frac{\Delta_{r,k}f}{|x'|_k^{\frac{\alpha-4}{2}}}
-(k-1)\,\frac{1}{|x'|_k^{\frac{\alpha-2}{2}}}\,{\partial_{r'}f}
\end{aligned}
\end{equation*}
and using \eqref{cross-radial} once again, we get
\begin{multline}\label{radial-split}
\left\|\frac{\partial_{r'}^2 f}{|x'|_k^{\frac{\alpha-4}{2}}}\right\|_{L^2(B'(0,R))}^2
=\left\|\frac{\Delta_{r,k}f}{|x'|_k^{\frac{\alpha-4}{2}}}\right\|_{L^2(B'(0,R))}^2
-(k-1)(\alpha-3)\left\|\frac{\partial_{r'}f}{|x'|_k^{\frac{\alpha-2}{2}}}\,
\right\|_{L^2(B'(0,R))}^2 .
\end{multline}
 
(I) Lemma~\ref{Unified_Hardy} with $b=2$ gives
\begin{multline*}
\left(\frac{c}{2}\right)^2\left\|\frac{f}{|x'|_k^{\frac{\alpha}{2}}\left(1-\left(\frac{|x'|_k}{R}\right)^c\right)}\right\|_{L^2(B'(0,R))}^2\\
+\frac{c(k-\alpha-c)}{2}\left\|\frac{f}{|x'|_k^{\frac{\alpha}{2}}\left(1-\left(\frac{|x'|_k}{R}\right)^c\right)^{\frac12}}\right\|_{L^2(B'(0,R))}^2\\
+\left\|\frac{\partial_{r'}f}{|x'|_k^{\frac{\alpha-2}{2}}}\,
+\frac{c}{2}\,\frac{f}{|x'|_k^{\frac{\alpha}{2}}\left(1-\left(\frac{|x'|_k}{R}\right)^c\right)}\right\|_{L^2(B'(0,R))}^2
=\left\|\frac{\partial_{r'}f}{|x'|_k^{\frac{\alpha-2}{2}}}\,\right\|_{L^2(B'(0,R))}^2 .
\end{multline*}
Since $k+\alpha-4\neq0$, the right-hand side can be expressed by means of
\eqref{radial-square}, and we arrive at \eqref{unified-I}.
 
(II) Lemma~\ref{Unified_Hardy} with $b=4$ gives
\begin{multline}\label{unified-step1}
\left(\frac{3c}{2}\right)^2\left\|\frac{f}{|x'|_k^{\frac{\alpha}{2}}\left(1-\left(\frac{|x'|_k}{R}\right)^c\right)^{2}}\right\|_{L^2(B'(0,R))}^2
+\frac{3c(k-\alpha-3c)}{2}\left\|\frac{f}{|x'|_k^{\frac{\alpha}{2}}\left(1-\left(\frac{|x'|_k}{R}\right)^c\right)^{\frac32}}\right\|_{L^2(B'(0,R))}^2\\
+\left\|\frac{\partial_{r'}f}{|x'|_k^{\frac{\alpha-2}{2}}\left(1-\left(\frac{|x'|_k}{R}\right)^c\right)}\,
+\frac{3c}{2}\,\frac{f}{|x'|_k^{\frac{\alpha}{2}}\left(1-\left(\frac{|x'|_k}{R}\right)^c\right)^{2}}\right\|_{L^2(B'(0,R))}^2\\
=\left\|\frac{\partial_{r'}f}{|x'|_k^{\frac{\alpha-2}{2}}\left(1-\left(\frac{|x'|_k}{R}\right)^c\right)}\,\right\|_{L^2(B'(0,R))}^2 .
\end{multline}
Since ${\partial_{r'}f}\in C_0^\infty(B'(0,R)\setminus\{x'=0\})$,
we may also apply Lemma~\ref{Unified_Hardy} to ${\partial_{r'}f}$
with $b=2$ and $\alpha-2$ in place of $\alpha$. This yields
\begin{multline}\label{unified-step2}
\left(\frac{c}{2}\right)^2\left\|\frac{\partial_{r'}f}{|x'|_k^{\frac{\alpha-2}{2}}\left(1-\left(\frac{|x'|_k}{R}\right)^c\right)}\,\right\|_{L^2(B'(0,R))}^2\\
+\frac{c(k-\alpha+2-c)}{2}\left\|\frac{\partial_{r'}f}{|x'|_k^{\frac{\alpha-2}{2}}\left(1-\left(\frac{|x'|_k}{R}\right)^c\right)^{\frac12}}\,\right\|_{L^2(B'(0,R))}^2\\
+\left\|\frac{\partial_{r'}^2 f}{|x'|_k^{\frac{\alpha-4}{2}}}
+\frac{c}{2}\,\frac{\partial_{r'}f}{|x'|_k^{\frac{\alpha-2}{2}}\left(1-\left(\frac{|x'|_k}{R}\right)^c\right)}\,\right\|_{L^2(B'(0,R))}^2
=\left\|\frac{\partial_{r'}^2 f}{|x'|_k^{\frac{\alpha-4}{2}}}\right\|_{L^2(B'(0,R))}^2 .
\end{multline}
Multiplying \eqref{unified-step1} by $(c/2)^2$ and substituting the result into
the first term on the left-hand side of \eqref{unified-step2}, we express the
right-hand side of \eqref{unified-step2} in terms of $f$ and
${\partial_{r'}f}$. It remains to replace it by means of
\eqref{radial-split}, which gives \eqref{unified-II}.
\end{proof}
 
\begin{proof}[Proof of Corollary~\ref{cor:unified}] We first prove the inequalities for functions
$f\in C_0^\infty(B'(0,R)\setminus\{x'=0\})$. (i) If $k+\alpha-4=0$, the left-hand side of \eqref{unified-ineq-I} vanishes
and there is nothing to prove. Otherwise we multiply \eqref{unified-I} by $\left(\frac{k+\alpha-4}{2}\right)^2$. If
$c\leq k-\alpha$, the second and the third terms on the left-hand side are
nonnegative, while the right-hand side does not exceed
$\left\|\frac{\Delta_{r,k}f}{|x'|_k^{\frac{\alpha-4}{2}}}\right\|_{L^2(B'(0,R))}^2$.
 
(ii) If $3\le\alpha\le k-3c$, then $k-\alpha-3c\ge0$,
$k-\alpha+2-c\ge2+2c>0$ and $(k-1)(\alpha-3)\ge0$. Hence all terms on the left-hand side of
\eqref{unified-II} except the first one are nonnegative.

To see sharpness in (i) when $c=k-\alpha$, choose
$0\ne\chi\in C_0^\infty((-2,-1))$ and set
\[
f_L(x',x'')=
r^{\frac{\alpha-k}{2}}
\chi\left(\frac{\log(r/R)}{L}\right)\psi(x''),
\qquad r=|x'|_k,
\]
where $\psi\in C_0^\infty(\mathbb R^{n-k})$ is
nonzero when $k<n$, and is omitted when $k=n$.
As $L\to\infty$, the support approaches $r=0$,
so $1-(r/R)^c\to1$ uniformly. The same calculation
as in the sharpness proof of
Corollary~\ref{cor:improved} shows that the
quotient in \eqref{unified-ineq-I} tends to
$\big(c(k+\alpha-4)/4\big)^2$.

To prove sharpness in (ii), we use a boundary
concentration argument as in
\cite[Theorem~3.1(II)]{Sano}.
Put $t=R-r$ and choose
$0\ne\chi\in C_0^\infty((-2,-1))$. Set
\[
f_L(x',x'')=
t^{3/2}\chi\left(\frac{\log(t/R)}{L}\right)
\psi(x''),
\]
where $\psi$ is chosen as above.
On the support of $f_L$, as $L\to\infty$,
\[
r=R+o(1),\qquad
1-(r/R)^c=\frac{ct}{R}(1+o(1))
\]
uniformly. Writing $s=\log(t/R)/L$, we have
\[
\partial_r^2 f_L
=t^{-1/2}
\left(\frac34\chi(s)+\frac{2}{L}\chi'(s)
+\frac{1}{L^2}\chi''(s)\right)\psi(x'').
\]
The contribution of $(k-1)r^{-1}\partial_r f_L$
is of lower order. Hence, using $dt/t=L\,ds$,
we obtain
\[
\frac{\displaystyle
\int_{B'(0,R)}r^{4-\alpha}|\Delta_{r,k}f_L|^2\,dx}
{\displaystyle
\int_{B'(0,R)}
\frac{|f_L|^2}{r^\alpha(1-(r/R)^c)^4}\,dx}
\longrightarrow
\frac{9c^4}{16}
\]
as $L\to\infty$. This proves sharpness.

Finally, both parameter ranges imply $\alpha<k$.
To extend the inequalities to
$f\in C_0^\infty(B'(0,R))$, let
\[
f_\varepsilon(x',x'')
=\eta\left(\frac{|x'|_k}{\varepsilon}\right)
f(x',x''),
\]
where $\eta$ is smooth, vanishes on $[0,1]$,
and equals $1$ on $[2,\infty)$.
Writing $r=|x'|_k$, the product rule and
polar coordinates give
\[
\left\|\frac{\Delta_{r,k}(f_\varepsilon-f)}
{r^{(\alpha-4)/2}}\right\|_2^2
=O(\varepsilon^{k-\alpha})\longrightarrow0.
\]
The corresponding weighted norms on the
left-hand sides also converge, since
$\alpha<k$ and the boundary-weight factors
are bounded near $r=0$. Passing to the limit
proves both inequalities for the stated class.

\end{proof}

\begin{proof}[Proof of Corollary~\ref{cor:full-sharp-range}] Let $r:=|x'|_k$ and $c:=k-\alpha$. Apply Corollary~\ref{cor} with exponent $(\alpha-4)/2$.
Its hypothesis is $(\alpha-2)^2\leq(k-1)^2+1$. Since $\alpha<k$,
this is equivalent to the stated lower bound on $\alpha$.
Combining the comparison with \eqref{unified-ineq-I} proves
sufficiency for functions supported away from the axis.
For the cutoffs $f_\varepsilon$ in the preceding proof, the
product rule also gives
\[
\int_{B'(0,R)}r^{4-\alpha}
|\Delta_{x'}(f_\varepsilon-f)|^2\,dx
=O(\varepsilon^{k-\alpha}).
\]
Passing to the limit gives the inequality for the stated class.
The functions $f_L$ in the proof of Corollary~\ref{cor:unified}(i)
are radial in $x'$, so they also prove sharpness for $\Delta_{x'}$.

For necessity, put $\Gamma=(k-\alpha)(k+\alpha-4)/4$.
Multiply the same $f_L$ by a nonzero spherical harmonic $Y_1$
of degree one in $\omega=x'/r$. Since
$-\Delta_{\mathbb S^{k-1}}Y_1=(k-1)Y_1$,
\[
\Delta_{x'}(f_LY_1)
=\left(\Delta_{r,k}f_L-\frac{k-1}{r^2}f_L\right)Y_1.
\]
The logarithmic-cutoff calculation in the proof of
Corollary~\ref{cor:improved}, together with
$1-(r/R)^c\to1$ uniformly on the support, shows that the quotient
of the energy by the weighted integral tends to $(\Gamma+k-1)^2$.
The asserted inequality therefore requires
\[
0\leq(\Gamma+k-1)^2-\Gamma^2
=\frac{k-1}{2}\bigl((k-1)^2+1-(\alpha-2)^2\bigr).
\]
This gives the stated lower bound.
\end{proof}
 
\section{Homogeneous Lie group extensions}\label{sec:homogeneous}

We now extend the weighted radial Rellich identities to homogeneous Lie groups, using the
notation of Section~\ref{sec:preliminaries}. Thus $Q$ is the homogeneous dimension, $|\cdot|$
is a homogeneous quasi-norm, $\mathcal R=d/d|x|$ and $\mathcal R_2=\mathcal R^2+\frac{Q-1}{|x|}\mathcal R$.

\begin{thm}\label{hom:thm1}
Let $\mathbb G$ be a homogeneous Lie group of homogeneous dimension $Q$, let $|\cdot|$ be a homogeneous quasi-norm, and let $\alpha\in\mathbb R$. Then, for every complex-valued
$f\in C_0^\infty(\mathbb G\setminus\{0\})$,
\begin{multline}\label{hom:id1}
\left(\frac{Q(Q-\alpha)}{4}\right)^2
\left\|\frac{f}{|x|^{\frac{\alpha}{2}}}\right\|_{L^2(\mathbb G)}^2
=
\left\|\frac{\mathcal R_2f}{|x|^{\frac{\alpha-4}{2}}}\right\|_{L^2(\mathbb G)}^2
-
\frac{(\alpha-4)(2Q+\alpha-4)}{4}
\left\|\frac{\mathcal Rf}{|x|^{\frac{\alpha-2}{2}}}\right\|_{L^2(\mathbb G)}^2
\\
-
\left\|
\frac{\mathcal R_2f}{|x|^{\frac{\alpha-4}{2}}}
-
\frac{\alpha-4}{2}\frac{\mathcal Rf}{|x|^{\frac{\alpha-2}{2}}}
+
\frac{Q(Q-\alpha)}{4}\frac{f}{|x|^{\frac{\alpha}{2}}}
\right\|_{L^2(\mathbb G)}^2
-
\frac{Q(Q-\alpha)}{2}
\left\|
\frac{\mathcal Rf}{|x|^{\frac{\alpha-2}{2}}}
+
\frac{Q-\alpha}{2}\frac{f}{|x|^{\frac{\alpha}{2}}}
\right\|_{L^2(\mathbb G)}^2.
\end{multline}
In particular, if $Q\geq\alpha\geq4$, then
\begin{equation}\label{hom:ineq1}
\left(\frac{Q(Q-\alpha)}{4}\right)^2
\left\|\frac{f}{|x|^{\frac{\alpha}{2}}}\right\|_{L^2(\mathbb G)}^2
\leq
\left\|\frac{\mathcal R_2f}{|x|^{\frac{\alpha-4}{2}}}\right\|_{L^2(\mathbb G)}^2.
\end{equation}
\end{thm}

\begin{thm}\label{hom:thm2}
Let $\mathbb G$ be a homogeneous Lie group of homogeneous dimension $Q$, let $|\cdot|$ be a homogeneous quasi-norm, and let $\alpha\neq0$. Then for every complex-valued $f\in C_0^\infty(\mathbb G\setminus\{0\})$,
\begin{multline}\label{hom:id2}
\left(\frac{Q(Q-\alpha)}{4}\right)^2
\left\|\frac{f}{|x|^{\frac{\alpha}{2}}}\right\|_{L^2(\mathbb G)}^2
=
\left\|\frac{\mathcal R_2f}{|x|^{\frac{\alpha-4}{2}}}\right\|_{L^2(\mathbb G)}^2
-
\frac{(\alpha-4)(2Q+\alpha-4)}{4}
\left\|\frac{\mathcal Rf}{|x|^{\frac{\alpha-2}{2}}}\right\|_{L^2(\mathbb G)}^2
\\
-
\left(1+\frac{2Q(Q-\alpha)}{\alpha^2}\right)
\left\|
\frac{\mathcal R_2f}{|x|^{\frac{\alpha-4}{2}}}
-
\frac{\alpha-4}{2}\frac{\mathcal Rf}{|x|^{\frac{\alpha-2}{2}}}
+
\frac{Q(Q-\alpha)}{4}\frac{f}{|x|^{\frac{\alpha}{2}}}
\right\|_{L^2(\mathbb G)}^2
\\
+
\frac{2Q(Q-\alpha)}{\alpha^2}
\left\|
\frac{\mathcal R_2f}{|x|^{\frac{\alpha-4}{2}}}
-
(\alpha-2)\frac{\mathcal Rf}{|x|^{\frac{\alpha-2}{2}}}
+
\frac{(Q-\alpha)^2}{4}\frac{f}{|x|^{\frac{\alpha}{2}}}
\right\|_{L^2(\mathbb G)}^2.
\end{multline}
If $Q<\alpha$ and $\alpha\geq4$, all terms after the first norm on the right-hand side are nonpositive, and hence \eqref{hom:ineq1} remains valid.
\end{thm}

\begin{rem}
For $\alpha=4$, Theorems~\ref{hom:thm1} and \ref{hom:thm2} give identities for the radial
part of the Rellich inequality on homogeneous groups, in the spirit of
Ruzhansky--Suragan \cite{Hardy} and Nguyen \cite{VanHoangNguyen2017}.
\end{rem}

\begin{proof}[Proofs of Theorems~\ref{hom:thm1} and \ref{hom:thm2}]
For each $y\in\mathfrak S$, the
function $r\mapsto f(ry)$ has compact support in $(0,\infty)$ and
$\mathcal Rf(ry)=\frac{d}{dr}f(ry)$. Hence, by \eqref{prelim:polar}, all integrals reduce to
integrals in $r$ with the measure $r^{Q-1}dr$, and integration by parts in $r$ produces no
boundary terms. Using $2\operatorname{Re}\big(\tfrac{d}{dr}f(ry)\,\overline{f(ry)}\big)=\tfrac{d}{dr}|f(ry)|^2$,
the analogous formula for $\frac{d}{dr}f(ry)$, and
$\frac{d^2}{dr^2}f(ry)\,\overline{f(ry)}=\frac{d}{dr}\big(\frac{d}{dr}f(ry)\,\overline{f(ry)}\big)-\big|\frac{d}{dr}f(ry)\big|^2$,
we obtain
\begin{align}
&\operatorname{Re}\left\langle\frac{\mathcal Rf}{|x|^{\frac{\alpha-2}{2}}},\frac{f}{|x|^{\frac\alpha2}}\right\rangle
=\frac12\int_{\mathfrak S}\int_0^\infty\frac{d}{dr}|f(ry)|^2\,r^{Q-\alpha}\,dr\,d\sigma(y)
=-\frac{Q-\alpha}{2}\left\|\frac{f}{|x|^{\frac\alpha2}}\right\|_{L^2(\mathbb G)}^2,\label{hom:P1}\\
&\operatorname{Re}\left\langle\frac{\mathcal R_2f}{|x|^{\frac{\alpha-4}{2}}},\frac{\mathcal Rf}{|x|^{\frac{\alpha-2}{2}}}\right\rangle
=\frac{Q+\alpha-4}{2}\left\|\frac{\mathcal Rf}{|x|^{\frac{\alpha-2}{2}}}\right\|_{L^2(\mathbb G)}^2,\label{hom:P2}\\
&\operatorname{Re}\left\langle\frac{\mathcal R_2f}{|x|^{\frac{\alpha-4}{2}}},\frac{f}{|x|^{\frac\alpha2}}\right\rangle
=-\left\|\frac{\mathcal Rf}{|x|^{\frac{\alpha-2}{2}}}\right\|_{L^2(\mathbb G)}^2
-\frac{(\alpha-2)(Q-\alpha)}{2}\left\|\frac{f}{|x|^{\frac\alpha2}}\right\|_{L^2(\mathbb G)}^2 .\label{hom:P3}
\end{align}

We expand the squares on the right-hand side of \eqref{hom:id1} by means of
\eqref{hom:P1}--\eqref{hom:P3}. All terms containing $\mathcal R_2f$ and $\mathcal Rf$ cancel,
and the coefficient of $\big\|f/|x|^{\frac\alpha2}\big\|^2$ equals
\[
-\left(\frac{Q(Q-\alpha)}{4}\right)^2+\frac{\alpha Q(Q-\alpha)^2}{8}+\frac{Q(Q-\alpha)^3}{8}
=\left(\frac{Q(Q-\alpha)}{4}\right)^2 .
\]
This proves \eqref{hom:id1}. In the same way, \eqref{hom:P1}--\eqref{hom:P3} give
\begin{multline*}
\left\|
\frac{\mathcal R_2f}{|x|^{\frac{\alpha-4}{2}}}
-\frac{\alpha-4}{2}\frac{\mathcal Rf}{|x|^{\frac{\alpha-2}{2}}}
+\frac{Q(Q-\alpha)}{4}\frac{f}{|x|^{\frac{\alpha}{2}}}
\right\|^2
\\-\left\|
\frac{\mathcal R_2f}{|x|^{\frac{\alpha-4}{2}}}
-(\alpha-2)\frac{\mathcal Rf}{|x|^{\frac{\alpha-2}{2}}}
+\frac{(Q-\alpha)^2}{4}\frac{f}{|x|^{\frac{\alpha}{2}}}
\right\|^2\\
=\frac{\alpha^2}{4}
\left\|
\frac{\mathcal Rf}{|x|^{\frac{\alpha-2}{2}}}
+\frac{Q-\alpha}{2}\frac{f}{|x|^{\frac{\alpha}{2}}}
\right\|^2 .
\end{multline*}
Since $\alpha\neq0$, substituting this into the last term of \eqref{hom:id1} proves
\eqref{hom:id2}.

If $Q\geq\alpha\geq4$, all terms subtracted in \eqref{hom:id1} are nonnegative. If $Q<\alpha$
and $\alpha\geq4$, then $\frac{2Q(Q-\alpha)}{\alpha^2}<0$ and
$1+\frac{2Q(Q-\alpha)}{\alpha^2}=\frac{(\alpha-Q)^2+Q^2}{\alpha^2}>0$. In both cases
\eqref{hom:ineq1} follows from the signs of the remainder coefficients.
\end{proof}

We now establish the homogeneous-group counterparts
of Theorem~\ref{Unified Rellich identity}.
The corresponding Rellich inequalities were obtained
in \cite[Theorems~1.13 and~1.15]{SY23}.
Here we derive exact $L^2$-Rellich identities for
complex-valued functions, with explicit remainder
terms and without the parameter restrictions
required for the corresponding inequalities.
Here $B_{\mathbb G}(0,R)=\{x\in\mathbb G:|x|<R\}$.

\begin{thm}\label{hom:unified}
Let $\mathbb G$ be a homogeneous Lie group of homogeneous dimension $Q$ with a
homogeneous quasi-norm $|\cdot|$, let $R>0$, $c>0$ and $\alpha\in\mathbb R$, and let
$f\in C_0^\infty(B_{\mathbb G}(0,R)\setminus\{0\})$.
\begin{enumerate}[label=\textup{(\Roman*)}]
\item If $Q+\alpha-4\neq0$, then
\begin{multline}\label{hom:unified-I}
\left(\frac{c}{2}\right)^2
\left\|\frac{f}{|x|^{\frac\alpha2}\left(1-\left(\frac{|x|}{R}\right)^c\right)}\right\|_{L^2(B_{\mathbb G}(0,R))}^2
+\frac{c(Q-\alpha-c)}{2}
\left\|\frac{f}{|x|^{\frac\alpha2}\left(1-\left(\frac{|x|}{R}\right)^c\right)^{\frac12}}\right\|_{L^2(B_{\mathbb G}(0,R))}^2\\
+\left\|\frac{\mathcal Rf}{|x|^{\frac{\alpha-2}{2}}}
+\frac{c}{2}\,\frac{f}{|x|^{\frac\alpha2}\left(1-\left(\frac{|x|}{R}\right)^c\right)}\right\|_{L^2(B_{\mathbb G}(0,R))}^2\\
=\frac{4}{(Q+\alpha-4)^2}
\Biggl(\left\|\frac{\mathcal R_2f}{|x|^{\frac{\alpha-4}{2}}}\right\|_{L^2(B_{\mathbb G}(0,R))}^2
-\left\|\frac{\mathcal R_2f}{|x|^{\frac{\alpha-4}{2}}}
-\frac{Q+\alpha-4}{2}\,\frac{\mathcal Rf}{|x|^{\frac{\alpha-2}{2}}}\right\|_{L^2(B_{\mathbb G}(0,R))}^2\Biggr).
\end{multline}
\item The following identity holds:
\begin{multline}\label{hom:unified-II}
\left(\frac{3c^2}{4}\right)^2
\left\|\frac{f}{|x|^{\frac\alpha2}\left(1-\left(\frac{|x|}{R}\right)^c\right)^{2}}\right\|_{L^2(B_{\mathbb G}(0,R))}^2
+\frac{3c^3(Q-\alpha-3c)}{8}
\left\|\frac{f}{|x|^{\frac\alpha2}\left(1-\left(\frac{|x|}{R}\right)^c\right)^{\frac32}}\right\|_{L^2(B_{\mathbb G}(0,R))}^2\\
+\frac{c(Q-\alpha+2-c)}{2}
\left\|\frac{\mathcal Rf}{|x|^{\frac{\alpha-2}{2}}\left(1-\left(\frac{|x|}{R}\right)^c\right)^{\frac12}}\right\|_{L^2(B_{\mathbb G}(0,R))}^2
+(Q-1)(\alpha-3)\left\|\frac{\mathcal Rf}{|x|^{\frac{\alpha-2}{2}}}\right\|_{L^2(B_{\mathbb G}(0,R))}^2\\
+\left(\frac{c}{2}\right)^2
\left\|\frac{\mathcal Rf}{|x|^{\frac{\alpha-2}{2}}\left(1-\left(\frac{|x|}{R}\right)^c\right)}
+\frac{3c}{2}\,\frac{f}{|x|^{\frac\alpha2}\left(1-\left(\frac{|x|}{R}\right)^c\right)^{2}}\right\|_{L^2(B_{\mathbb G}(0,R))}^2\\
+\left\|\frac{\mathcal R^2f}{|x|^{\frac{\alpha-4}{2}}}
+\frac{c}{2}\,\frac{\mathcal Rf}{|x|^{\frac{\alpha-2}{2}}\left(1-\left(\frac{|x|}{R}\right)^c\right)}\right\|_{L^2(B_{\mathbb G}(0,R))}^2
=\left\|\frac{\mathcal R_2f}{|x|^{\frac{\alpha-4}{2}}}\right\|_{L^2(B_{\mathbb G}(0,R))}^2 .
\end{multline}
\end{enumerate}
\end{thm}

\begin{cor}\label{hom:unified-cor}
Let $\mathbb G$ be a homogeneous Lie group of homogeneous dimension $Q$ with a
homogeneous quasi-norm $|\cdot|$, let $R>0$, $c>0$ and $\alpha\in\mathbb R$, and let
$f\in C_0^\infty(B_{\mathbb G}(0,R)\setminus\{0\})$.
\begin{enumerate}[label=\textup{(\roman*)}]
\item If $c\leq Q-\alpha$, then
\[
\left(\frac{c\,(Q+\alpha-4)}{4}\right)^2
\left\|\frac{f}{|x|^{\frac\alpha2}\left(1-\left(\frac{|x|}{R}\right)^c\right)}\right\|_{L^2(B_{\mathbb G}(0,R))}^2
\leq\left\|\frac{\mathcal R_2f}{|x|^{\frac{\alpha-4}{2}}}\right\|_{L^2(B_{\mathbb G}(0,R))}^2 .
\]
\item If $3\leq\alpha\leq Q-3c$, then
\[
\left(\frac{3c^2}{4}\right)^2
\left\|\frac{f}{|x|^{\frac\alpha2}\left(1-\left(\frac{|x|}{R}\right)^c\right)^{2}}\right\|_{L^2(B_{\mathbb G}(0,R))}^2
\leq\left\|\frac{\mathcal R_2f}{|x|^{\frac{\alpha-4}{2}}}\right\|_{L^2(B_{\mathbb G}(0,R))}^2 .
\]
\end{enumerate}
\end{cor}

\begin{proof}[Proof of Theorem~\ref{hom:unified} and Corollary~\ref{hom:unified-cor}] For each $y\in\mathfrak S$, the function $r\mapsto f(D_r y)$
is smooth and compactly supported in $(0,R)$, and its derivative
is $\mathcal Rf(D_r y)$. Thus, \eqref{prelim:polar} allows us to
integrate by parts in $r$ with measure $r^{Q-1}\,dr$.

Since $2\operatorname{Re}\big(\frac{d}{dr}f(ry)\,\overline{f(ry)}\big)=\frac{d}{dr}|f(ry)|^2$,
integration by parts in $r$ gives
\begin{multline*}
2\operatorname{Re}\left\langle
\frac{\mathcal Rf}{|x|^{\frac{\alpha-2}{2}}},\,
\frac{f}{|x|^{\frac\alpha2}\left(1-\left(\frac{|x|}{R}\right)^c\right)}\right\rangle
=-\int_{\mathfrak S}\int_0^R|f(ry)|^2\,
\frac{d}{dr}\left(\frac{r^{Q-\alpha}}{1-\left(\frac{r}{R}\right)^c}\right)dr\,d\sigma(y)\\
=-(Q-\alpha-c)\left\|\frac{f}{|x|^{\frac\alpha2}\left(1-\left(\frac{|x|}{R}\right)^c\right)^{\frac12}}\right\|_{L^2(B_{\mathbb G}(0,R))}^2
-c\left\|\frac{f}{|x|^{\frac\alpha2}\left(1-\left(\frac{|x|}{R}\right)^c\right)}\right\|_{L^2(B_{\mathbb G}(0,R))}^2 ,
\end{multline*}
where we used
\[
\frac{d}{dr}\left(\frac{r^{Q-\alpha}}{1-\left(\frac{r}{R}\right)^c}\right)
=r^{Q-\alpha-1}\left(\frac{Q-\alpha-c}{1-\left(\frac{r}{R}\right)^c}
+\frac{c}{\left(1-\left(\frac{r}{R}\right)^c\right)^{2}}\right).
\]
Expanding the square, we obtain
\begin{multline}\label{hom:hardy1}
\left(\frac{c}{2}\right)^2
\left\|\frac{f}{|x|^{\frac\alpha2}\left(1-\left(\frac{|x|}{R}\right)^c\right)}\right\|_{L^2(B_{\mathbb G}(0,R))}^2
+\frac{c(Q-\alpha-c)}{2}
\left\|\frac{f}{|x|^{\frac\alpha2}\left(1-\left(\frac{|x|}{R}\right)^c\right)^{\frac12}}\right\|_{L^2(B_{\mathbb G}(0,R))}^2\\
+\left\|\frac{\mathcal Rf}{|x|^{\frac{\alpha-2}{2}}}
+\frac{c}{2}\,\frac{f}{|x|^{\frac\alpha2}\left(1-\left(\frac{|x|}{R}\right)^c\right)}\right\|_{L^2(B_{\mathbb G}(0,R))}^2
=\left\|\frac{\mathcal Rf}{|x|^{\frac{\alpha-2}{2}}}\right\|_{L^2(B_{\mathbb G}(0,R))}^2 .
\end{multline}
The same computation with $\left(1-\left(\frac{r}{R}\right)^c\right)^{-3}$ in place of
$\left(1-\left(\frac{r}{R}\right)^c\right)^{-1}$ gives
\begin{multline}\label{hom:hardy2}
\left(\frac{3c}{2}\right)^2
\left\|\frac{f}{|x|^{\frac\alpha2}\left(1-\left(\frac{|x|}{R}\right)^c\right)^{2}}\right\|_{L^2(B_{\mathbb G}(0,R))}^2
+\frac{3c(Q-\alpha-3c)}{2}
\left\|\frac{f}{|x|^{\frac\alpha2}\left(1-\left(\frac{|x|}{R}\right)^c\right)^{\frac32}}\right\|_{L^2(B_{\mathbb G}(0,R))}^2\\
+\left\|\frac{\mathcal Rf}{|x|^{\frac{\alpha-2}{2}}\left(1-\left(\frac{|x|}{R}\right)^c\right)}
+\frac{3c}{2}\,\frac{f}{|x|^{\frac\alpha2}\left(1-\left(\frac{|x|}{R}\right)^c\right)^{2}}\right\|_{L^2(B_{\mathbb G}(0,R))}^2
=\left\|\frac{\mathcal Rf}{|x|^{\frac{\alpha-2}{2}}\left(1-\left(\frac{|x|}{R}\right)^c\right)}\right\|_{L^2(B_{\mathbb G}(0,R))}^2 .
\end{multline}
Applying \eqref{hom:hardy1} to $\mathcal Rf$ in place of $f$ and with $\alpha-2$ in place of
$\alpha$,
we obtain
\begin{multline}\label{hom:hardy3}
\left(\frac{c}{2}\right)^2
\left\|\frac{\mathcal Rf}{|x|^{\frac{\alpha-2}{2}}\left(1-\left(\frac{|x|}{R}\right)^c\right)}\right\|_{L^2(B_{\mathbb G}(0,R))}^2
+\frac{c(Q-\alpha+2-c)}{2}
\left\|\frac{\mathcal Rf}{|x|^{\frac{\alpha-2}{2}}\left(1-\left(\frac{|x|}{R}\right)^c\right)^{\frac12}}\right\|_{L^2(B_{\mathbb G}(0,R))}^2\\
+\left\|\frac{\mathcal R^2f}{|x|^{\frac{\alpha-4}{2}}}
+\frac{c}{2}\,\frac{\mathcal Rf}{|x|^{\frac{\alpha-2}{2}}\left(1-\left(\frac{|x|}{R}\right)^c\right)}\right\|_{L^2(B_{\mathbb G}(0,R))}^2
=\left\|\frac{\mathcal R^2f}{|x|^{\frac{\alpha-4}{2}}}\right\|_{L^2(B_{\mathbb G}(0,R))}^2 .
\end{multline}

Next, by \eqref{hom:P2},
\[
\operatorname{Re}\left\langle\frac{\mathcal R_2f}{|x|^{\frac{\alpha-4}{2}}},
\frac{\mathcal Rf}{|x|^{\frac{\alpha-2}{2}}}\right\rangle
=\frac{Q+\alpha-4}{2}\left\|\frac{\mathcal Rf}{|x|^{\frac{\alpha-2}{2}}}\right\|_{L^2(B_{\mathbb G}(0,R))}^2 .
\]
Expanding the square, we get
\begin{equation}\label{hom:unified-square}
\begin{aligned}
\left\|\frac{\mathcal R_2f}{|x|^{\frac{\alpha-4}{2}}}
-\frac{Q+\alpha-4}{2}\,\frac{\mathcal Rf}{|x|^{\frac{\alpha-2}{2}}}\right\|_{L^2(B_{\mathbb G}(0,R))}^2
&=\left\|\frac{\mathcal R_2f}{|x|^{\frac{\alpha-4}{2}}}\right\|_{L^2(B_{\mathbb G}(0,R))}^2\\
&-\left(\frac{Q+\alpha-4}{2}\right)^2\left\|\frac{\mathcal Rf}{|x|^{\frac{\alpha-2}{2}}}\right\|_{L^2(B_{\mathbb G}(0,R))}^2 .
\end{aligned}
\end{equation}
Moreover, since $\mathcal R^2f=\mathcal R_2f-\frac{Q-1}{|x|}\mathcal Rf$, the same scalar
product gives
\begin{equation}\label{hom:unified-split}
\left\|\frac{\mathcal R^2f}{|x|^{\frac{\alpha-4}{2}}}\right\|_{L^2(B_{\mathbb G}(0,R))}^2
=\left\|\frac{\mathcal R_2f}{|x|^{\frac{\alpha-4}{2}}}\right\|_{L^2(B_{\mathbb G}(0,R))}^2
-(Q-1)(\alpha-3)\left\|\frac{\mathcal Rf}{|x|^{\frac{\alpha-2}{2}}}\right\|_{L^2(B_{\mathbb G}(0,R))}^2 .
\end{equation}

(I) Since $Q+\alpha-4\neq0$, \eqref{hom:unified-square} gives
\begin{equation*}
\begin{split}
&\left\|\frac{\mathcal Rf}{|x|^{\frac{\alpha-2}{2}}}\right\|_{L^2(B_{\mathbb G}(0,R))}^2
\\
&=\frac{4}{(Q+\alpha-4)^2}\left(\left\|\frac{\mathcal R_2f}{|x|^{\frac{\alpha-4}{2}}}\right\|_{L^2(B_{\mathbb G}(0,R))}^2
-
\left\|\frac{\mathcal R_2f}{|x|^{\frac{\alpha-4}{2}}}
-\frac{Q+\alpha-4}{2}\,\frac{\mathcal Rf}{|x|^{\frac{\alpha-2}{2}}}\right\|_{L^2(B_{\mathbb G}(0,R))}^2\right).
\end{split}
\end{equation*}
Substituting this into the right-hand side of \eqref{hom:hardy1}, we obtain \eqref{hom:unified-I}.

(II) We multiply \eqref{hom:hardy2} by $\left(\frac c2\right)^2$. This expresses the first
term on the left-hand side of \eqref{hom:hardy3} as
\begin{multline*}
\left(\frac{3c^2}{4}\right)^2
\left\|\frac{f}{|x|^{\frac\alpha2}\left(1-\left(\frac{|x|}{R}\right)^c\right)^{2}}\right\|_{L^2(B_{\mathbb G}(0,R))}^2
+\frac{3c^3(Q-\alpha-3c)}{8}
\left\|\frac{f}{|x|^{\frac\alpha2}\left(1-\left(\frac{|x|}{R}\right)^c\right)^{\frac32}}\right\|_{L^2(B_{\mathbb G}(0,R))}^2\\
+\left(\frac{c}{2}\right)^2
\left\|\frac{\mathcal Rf}{|x|^{\frac{\alpha-2}{2}}\left(1-\left(\frac{|x|}{R}\right)^c\right)}
+\frac{3c}{2}\,\frac{f}{|x|^{\frac\alpha2}\left(1-\left(\frac{|x|}{R}\right)^c\right)^{2}}\right\|_{L^2(B_{\mathbb G}(0,R))}^2 .
\end{multline*}
We substitute this into \eqref{hom:hardy3}. Then we replace the right-hand side
$\big\|\mathcal R^2f/|x|^{\frac{\alpha-4}{2}}\big\|^2$ of \eqref{hom:hardy3} by means of
\eqref{hom:unified-split}, and move the term
$-(Q-1)(\alpha-3)\big\|\mathcal Rf/|x|^{\frac{\alpha-2}{2}}\big\|^2$ to the left-hand side.
This gives \eqref{hom:unified-II}.

Finally, we prove Corollary~\ref{hom:unified-cor}.

(i) If $Q+\alpha-4=0$ there is nothing to prove. Otherwise we multiply \eqref{hom:unified-I} by $\left(\frac{Q+\alpha-4}{2}\right)^2$. If $c\le Q-\alpha$,
then the second and third terms on the left-hand side are nonnegative. The right-hand side
does not exceed $\big\|\mathcal R_2f/|x|^{\frac{\alpha-4}{2}}\big\|^2$.

(ii) If $3\le\alpha\le Q-3c$, then $Q-\alpha-3c\ge0$, $Q-\alpha+2-c\ge2+2c>0$ and
$(Q-1)(\alpha-3)\ge0$. Hence all terms on the left-hand side of \eqref{hom:unified-II},
except the first one, are nonnegative.
\end{proof}

\section{Stratified Lie group extensions}\label{sec:stratified}

Let $\mathbb G$ be a stratified Lie group with the notation of
Section~\ref{sec:preliminaries}. Thus $N=\dim V_1$, $x'\in\mathbb R^N$ is the first-stratum
coordinate, and $\mathcal R_H$, $\mathcal R_{2,H}$ are the horizontal radial operators. The
singular set is $\{x'=0\}$.

For related horizontal Hardy--Rellich inequalities
on stratified groups, we refer to
\cite{RS17horizontal,RY20}.
Here we establish corresponding exact identities
involving horizontal radial operators.

\begin{thm}\label{strat:thm1}
Let $\mathbb{G}$ be a stratified Lie group with $N$ being the dimension of the first stratum. Let $\alpha\in\mathbb R$. Then for all complex-valued functions $f\in C_{0}^{\infty}(\mathbb{G}\backslash \{x'=0\})$ we have the following identity 
\begin{equation}\label{strat:id1}
\begin{aligned}
\left(\frac{N(N-\alpha)}{4}\right)^2
\left\|\frac{f}{|x'|^{\frac{\alpha}{2}}}\right\|_{L^2(\mathbb G)}^2
&=
\left\|\frac{\mathcal R_{2,H}f}{|x'|^{\frac{\alpha-4}{2}}}\right\|_{L^2(\mathbb G)}^2-
\frac{(\alpha-4)(2N+\alpha-4)}{4}
\left\|\frac{\mathcal R_Hf}{|x'|^{\frac{\alpha-2}{2}}}\right\|_{L^2(\mathbb G)}^2
\\
&-\frac{N(N-\alpha)}{2}
\left\|
\frac{\mathcal R_Hf}{|x'|^{\frac{\alpha-2}{2}}}
+
\frac{N-\alpha}{2}\frac{f}{|x'|^{\frac{\alpha}{2}}}
\right\|_{L^2(\mathbb G)}^2
\\
&-\left\|
\frac{\mathcal R_{2,H}f}{|x'|^{\frac{\alpha-4}{2}}}
-
\frac{\alpha-4}{2}\frac{\mathcal R_Hf}{|x'|^{\frac{\alpha-2}{2}}}
+
\frac{N(N-\alpha)}{4}\frac{f}{|x'|^{\frac{\alpha}{2}}}
\right\|_{L^2(\mathbb G)}^2.
\end{aligned}
\end{equation}
If $N\geq\alpha\geq4$, then
\begin{equation}\label{strat:ineq1}
\left(\frac{N(N-\alpha)}{4}\right)^2
\left\|\frac{f}{|x'|^{\frac{\alpha}{2}}}\right\|_{L^2(\mathbb G)}^2
\leq
\left\|\frac{\mathcal R_{2,H}f}{|x'|^{\frac{\alpha-4}{2}}}\right\|_{L^2(\mathbb G)}^2.
\end{equation}
\end{thm}

\begin{thm}\label{strat:thm2}
Let $\mathbb{G}$ be a stratified Lie group with $N$ being the dimension of the first stratum. Let $\alpha\in\mathbb R$ and  $\alpha\neq0$. Then for all complex-valued functions $f\in C_{0}^{\infty}(\mathbb{G}\backslash \{x'=0\})$ we have the following identity 
\begin{multline}\label{strat:id2}
\left(\frac{N(N-\alpha)}{4}\right)^2
\left\|\frac{f}{|x'|^{\frac{\alpha}{2}}}\right\|_{L^2(\mathbb G)}^2
=
\left\|\frac{\mathcal R_{2,H}f}{|x'|^{\frac{\alpha-4}{2}}}\right\|_{L^2(\mathbb G)}^2
-
\frac{(\alpha-4)(2N+\alpha-4)}{4}
\left\|\frac{\mathcal R_Hf}{|x'|^{\frac{\alpha-2}{2}}}\right\|_{L^2(\mathbb G)}^2
\\
-
\left(1+\frac{2N(N-\alpha)}{\alpha^2}\right)
\left\|
\frac{\mathcal R_{2,H}f}{|x'|^{\frac{\alpha-4}{2}}}
-
\frac{\alpha-4}{2}\frac{\mathcal R_Hf}{|x'|^{\frac{\alpha-2}{2}}}
+
\frac{N(N-\alpha)}{4}\frac{f}{|x'|^{\frac{\alpha}{2}}}
\right\|_{L^2(\mathbb G)}^2
\\
+
\frac{2N(N-\alpha)}{\alpha^2}
\left\|
\frac{\mathcal R_{2,H}f}{|x'|^{\frac{\alpha-4}{2}}}
-
(\alpha-2)\frac{\mathcal R_Hf}{|x'|^{\frac{\alpha-2}{2}}}
+
\frac{(N-\alpha)^2}{4}\frac{f}{|x'|^{\frac{\alpha}{2}}}
\right\|_{L^2(\mathbb G)}^2.
\end{multline}
If $N<\alpha$ and $\alpha\geq4$, then \eqref{strat:ineq1} holds as well.
\end{thm}

\begin{proof}[Proofs of Theorems~\ref{strat:thm1} and \ref{strat:thm2}]
Since each $X_j$ acts on functions of $x'$ as $\partial_{x'_j}$, we have
$X_j|x'|=\frac{x'_j}{|x'|}$ and $\mathcal R_H|x'|=1$. Since $X_j$ is left-invariant and Haar
measure on $\mathbb G$ is also right-invariant, $\int_{\mathbb G}X_j(\cdot)\,dx=0$ for every
compactly supported $C^1$ function. We apply this to
\[
\frac{x'_j}{|x'|^{\alpha}}\,|f|^2,
\qquad
\frac{x'_j}{|x'|^{\alpha-1}}\,\mathcal R_Hf\,\overline f,
\qquad
\frac{x'_j}{|x'|^{\alpha-2}}\,|\mathcal R_Hf|^2,
\]
sum over $j$, and use \eqref{prelim:horizontal-div} together with
$2\operatorname{Re}(\mathcal R_Hf\,\overline f)=\mathcal R_H|f|^2$,
$\mathcal R_H(\mathcal R_Hf\,\overline f)=\mathcal R_H^2f\,\overline f+|\mathcal R_Hf|^2$,
$2\operatorname{Re}(\mathcal R_H^2f\,\overline{\mathcal R_Hf})=\mathcal R_H|\mathcal R_Hf|^2$ and
$\mathcal R_{2,H}=\mathcal R_H^2+\frac{N-1}{|x'|}\mathcal R_H$. This gives
\begin{align}
\operatorname{Re}\left\langle\frac{\mathcal R_Hf}{|x'|^{\frac{\alpha-2}{2}}},\frac{f}{|x'|^{\frac\alpha2}}\right\rangle
&=-\frac{N-\alpha}{2}\left\|\frac{f}{|x'|^{\frac\alpha2}}\right\|_{L^2(\mathbb G)}^2,\label{strat:P1}\\
\operatorname{Re}\left\langle\frac{\mathcal R_{2,H}f}{|x'|^{\frac{\alpha-4}{2}}},\frac{\mathcal R_Hf}{|x'|^{\frac{\alpha-2}{2}}}\right\rangle
&=\frac{N+\alpha-4}{2}\left\|\frac{\mathcal R_Hf}{|x'|^{\frac{\alpha-2}{2}}}\right\|_{L^2(\mathbb G)}^2,\label{strat:P2}\\
\operatorname{Re}\left\langle\frac{\mathcal R_{2,H}f}{|x'|^{\frac{\alpha-4}{2}}},\frac{f}{|x'|^{\frac\alpha2}}\right\rangle
&=-\left\|\frac{\mathcal R_Hf}{|x'|^{\frac{\alpha-2}{2}}}\right\|_{L^2(\mathbb G)}^2
-\frac{(\alpha-2)(N-\alpha)}{2}\left\|\frac{f}{|x'|^{\frac\alpha2}}\right\|_{L^2(\mathbb G)}^2 .\label{strat:P3}
\end{align}
The rest of the proof uses only the integration-by-parts identities
\eqref{strat:P1}--\eqref{strat:P3}. These coincide with \eqref{hom:P1}--\eqref{hom:P3}, with
$Q$, $|x|$, $\mathcal R$, $\mathcal R_2$ replaced by $N$, $|x'|$, $\mathcal R_H$,
$\mathcal R_{2,H}$. The proofs of Theorems~\ref{hom:thm1} and \ref{hom:thm2} use only these
relations and expansions of squares in $L^2$, so they give \eqref{strat:id1},
\eqref{strat:id2} and \eqref{strat:ineq1}. No commutator terms arise, since only
$\mathcal R_H$, $\mathcal R_H^2=\mathcal R_H\circ\mathcal R_H$ and multiplication by
functions of $|x'|$ are involved.
\end{proof}

Set $B_H(0,R):=\{x\in\mathbb G:|x'|<R\}$.

\begin{thm}\label{strat:bessel}
Let $0<R\leq\infty$, and let $V,W$ be positive $C^1$ functions on $(0,R)$. Assume that $(r^{N-1}V,r^{N-1}W)$ is a one-dimensional Bessel pair, with positive solution $\varphi_{V,W,R}$ of
\[
y''+\left(\frac{N-1}{r}+\frac{V'}V\right)y'+\frac WVy=0.
\]
Then, for every $f\in C_0^\infty(B_H(0,R)\setminus\{x'=0\})$,
\begin{equation}\label{strat:bessel-id}
\begin{split}
\int_{B_H(0,R)}V(|x'|)|\mathcal R_{2,H}f|^2\,dx
&=\int_{B_H(0,R)}W(|x'|)|\mathcal R_Hf|^2\,dx\\
&\quad+(N-1)\int_{B_H(0,R)}
\left(\frac{V(|x'|)}{|x'|^2}-\frac{V'(|x'|)}{|x'|}\right)|\mathcal R_Hf|^2\,dx\\
&\quad+\int_{B_H(0,R)}V(|x'|)\,\varphi_{V,W,R}^2(|x'|)
\left|\mathcal R_H\left(\frac{\mathcal R_Hf}{\varphi_{V,W,R}(|x'|)}\right)\right|^2\,dx.
\end{split}
\end{equation}
\end{thm}

\begin{proof}[Proof of Theorem \ref{strat:bessel}]
Since $X_j$ acts on functions of $x'$
as $\partial_{x'_j}$, for every $F\in C^1(0,R)$ we have
\begin{equation}\label{strat:radial-chain}
X_j\big(F(|x'|)\big)=F'(|x'|)\,\frac{x'_j}{|x'|},\qquad
\mathcal R_H\big(F(|x'|)\big)=F'(|x'|).
\end{equation}

Since $\mathcal R_{2,H}f=\mathcal R_H^2f+\frac{N-1}{|x'|}\mathcal R_Hf$ and
$2\operatorname{Re}\big(\mathcal R_H^2f\,\overline{\mathcal R_Hf}\big)=\mathcal R_H|\mathcal R_Hf|^2$,
we have
\[
V|\mathcal R_{2,H}f|^2
=V|\mathcal R_H^2f|^2+\frac{(N-1)^2V}{|x'|^2}|\mathcal R_Hf|^2
+(N-1)\,V\,\frac{x'}{|x'|^2}\cdot\nabla_H|\mathcal R_Hf|^2 .
\]
We apply $\int X_j(\cdot)\,dx=0$ to $V\,\frac{x'_j}{|x'|^2}\,|\mathcal R_Hf|^2$, which has compact
support in $B_H(0,R)\setminus\{x'=0\}$, and sum over $j$. By \eqref{prelim:horizontal-div}
with $\beta=2$ and \eqref{strat:radial-chain},
\[
\operatorname{div}_H\left(V\,\frac{x'}{|x'|^2}\right)=\frac{V'}{|x'|}+\frac{(N-2)V}{|x'|^2},
\]
so that
\[
(N-1)\int_{B_H(0,R)}V\,\frac{x'}{|x'|^2}\cdot\nabla_H|\mathcal R_Hf|^2\,dx
=-(N-1)\int_{B_H(0,R)}\left(\frac{V'}{|x'|}+\frac{(N-2)V}{|x'|^2}\right)|\mathcal R_Hf|^2\,dx .
\]
Since $(N-1)^2-(N-1)(N-2)=N-1$, this gives
\begin{equation}\label{strat:bessel-step}
\int_{B_H(0,R)} V|\mathcal R_{2,H}f|^2\,dx
=\int_{B_H(0,R)} V|\mathcal R_H^2 f|^2\,dx
+(N-1)\int_{B_H(0,R)}\left(\frac{V}{|x'|^2}-\frac{V'}{|x'|}\right)|\mathcal R_Hf|^2\,dx .
\end{equation}

We now treat the first term on the right-hand side. Multiplying the equation for
$\varphi_{V,W,R}$ by $r^{N-1}V(r)$, we obtain the divergence form
\begin{equation}\label{strat:bessel-div}
\big(r^{N-1}V(r)\varphi_{V,W,R}'(r)\big)'=-r^{N-1}W(r)\varphi_{V,W,R}(r),\qquad 0<r<R .
\end{equation}
Since $\varphi_{V,W,R}>0$ is of class $C^2$, the quotient
$\mathcal R_Hf/\varphi_{V,W,R}(|x'|)$ is of class $C^2$
and has compact support in $B_H(0,R)\setminus\{x'=0\}$. By \eqref{strat:radial-chain},
\[
\mathcal R_H^2f
=\varphi_{V,W,R}'\,\frac{\mathcal R_Hf}{\varphi_{V,W,R}}
+\varphi_{V,W,R}\,\mathcal R_H\left(\frac{\mathcal R_Hf}{\varphi_{V,W,R}}\right).
\]
Expanding the square, we get
\[
|\mathcal R_H^2f|^2
=\frac{\varphi_{V,W,R}'^{\,2}}{\varphi_{V,W,R}^2}\,|\mathcal R_Hf|^2
+\varphi_{V,W,R}^2\left|\mathcal R_H\left(\frac{\mathcal R_Hf}{\varphi_{V,W,R}}\right)\right|^2
+\varphi_{V,W,R}\,\varphi_{V,W,R}'\,\mathcal R_H\left|\frac{\mathcal R_Hf}{\varphi_{V,W,R}}\right|^2 .
\]
For the last term, we apply $\int X_j(\cdot)\,dx=0$ to
$V\varphi_{V,W,R}\varphi_{V,W,R}'\,\frac{x'_j}{|x'|}\,\big|\mathcal R_Hf/\varphi_{V,W,R}\big|^2$ and
sum over $j$. By \eqref{prelim:horizontal-div} and \eqref{strat:radial-chain}, for
$F\in C^1(0,R)$,
\[
\operatorname{div}_H\left(F(|x'|)\,\frac{x'}{|x'|}\right)
=F'(|x'|)+\frac{N-1}{|x'|}F(|x'|)
=|x'|^{1-N}\big(r^{N-1}F(r)\big)'\Big|_{r=|x'|}.
\]
With $F=V\varphi_{V,W,R}\varphi_{V,W,R}'$ and \eqref{strat:bessel-div}, we have
\[
\big(r^{N-1}V\varphi_{V,W,R}'\varphi_{V,W,R}\big)'
=\big(r^{N-1}V\varphi_{V,W,R}'\big)'\varphi_{V,W,R}+r^{N-1}V\varphi_{V,W,R}'^{\,2}
=r^{N-1}\big(V\varphi_{V,W,R}'^{\,2}-W\varphi_{V,W,R}^2\big).
\]
Therefore
\[
\int_{B_H(0,R)} V\varphi_{V,W,R}\varphi_{V,W,R}'\,\mathcal R_H\left|\frac{\mathcal R_Hf}{\varphi_{V,W,R}}\right|^2dx
=\int_{B_H(0,R)} W|\mathcal R_Hf|^2\,dx
-\int_{B_H(0,R)} V\frac{\varphi_{V,W,R}'^{\,2}}{\varphi_{V,W,R}^2}\,|\mathcal R_Hf|^2\,dx .
\]
Multiplying the expansion of $|\mathcal R_H^2f|^2$ by $V$ and integrating, the terms with
$\varphi_{V,W,R}'^{\,2}$ cancel, and we obtain
\[
\int_{B_H(0,R)} V|\mathcal R_H^2 f|^2\,dx
=\int_{B_H(0,R)} W|\mathcal R_H f|^2\,dx
+\int_{B_H(0,R)} V\varphi_{V,W,R}^2
\left|\mathcal R_H\left(\frac{\mathcal R_H f}{\varphi_{V,W,R}}\right)\right|^2dx .
\]
Substituting this into \eqref{strat:bessel-step} yields \eqref{strat:bessel-id}.
\end{proof}

\begin{thm}\label{strat:unified}
Let $\mathbb{G}$ be a stratified Lie group with $N$ being the dimension of the first stratum. Let $R>0$, $c>0$ and
$\alpha\in\mathbb R$, and let $f\in C_0^\infty(B_H(0,R)\setminus\{x'=0\})$.
\begin{enumerate}[label=\textup{(\Roman*)}]
\item If $N+\alpha-4\neq0$, then
\begin{multline}\label{strat:unified-I}
\left(\frac{c}{2}\right)^2
\left\|\frac{f}{|x'|^{\frac\alpha2}\left(1-\left(\frac{|x'|}{R}\right)^c\right)}\right\|_{L^2(B_H(0,R))}^2
+\frac{c(N-\alpha-c)}{2}
\left\|\frac{f}{|x'|^{\frac\alpha2}\left(1-\left(\frac{|x'|}{R}\right)^c\right)^{\frac12}}\right\|_{L^2(B_H(0,R))}^2\\
+\left\|\frac{\mathcal R_Hf}{|x'|^{\frac{\alpha-2}{2}}}
+\frac{c}{2}\,\frac{f}{|x'|^{\frac\alpha2}\left(1-\left(\frac{|x'|}{R}\right)^c\right)}\right\|_{L^2(B_H(0,R))}^2\\
=\frac{4}{(N+\alpha-4)^2}
\Biggl(\left\|\frac{\mathcal R_{2,H}f}{|x'|^{\frac{\alpha-4}{2}}}\right\|_{L^2(B_H(0,R))}^2
-\left\|\frac{\mathcal R_{2,H}f}{|x'|^{\frac{\alpha-4}{2}}}
-\frac{N+\alpha-4}{2}\,\frac{\mathcal R_Hf}{|x'|^{\frac{\alpha-2}{2}}}\right\|_{L^2(B_H(0,R))}^2\Biggr).
\end{multline}
\item The following identity holds:
\begin{multline}\label{strat:unified-II}
\left(\frac{3c^2}{4}\right)^2
\left\|\frac{f}{|x'|^{\frac\alpha2}\left(1-\left(\frac{|x'|}{R}\right)^c\right)^{2}}\right\|_{L^2(B_H(0,R))}^2
+\frac{3c^3(N-\alpha-3c)}{8}
\left\|\frac{f}{|x'|^{\frac\alpha2}\left(1-\left(\frac{|x'|}{R}\right)^c\right)^{\frac32}}\right\|_{L^2(B_H(0,R))}^2\\
+\frac{c(N-\alpha+2-c)}{2}
\left\|\frac{\mathcal R_Hf}{|x'|^{\frac{\alpha-2}{2}}\left(1-\left(\frac{|x'|}{R}\right)^c\right)^{\frac12}}\right\|_{L^2(B_H(0,R))}^2
+(N-1)(\alpha-3)\left\|\frac{\mathcal R_Hf}{|x'|^{\frac{\alpha-2}{2}}}\right\|_{L^2(B_H(0,R))}^2\\
+\left(\frac{c}{2}\right)^2
\left\|\frac{\mathcal R_Hf}{|x'|^{\frac{\alpha-2}{2}}\left(1-\left(\frac{|x'|}{R}\right)^c\right)}
+\frac{3c}{2}\,\frac{f}{|x'|^{\frac\alpha2}\left(1-\left(\frac{|x'|}{R}\right)^c\right)^{2}}\right\|_{L^2(B_H(0,R))}^2\\
+\left\|\frac{\mathcal R_H^2f}{|x'|^{\frac{\alpha-4}{2}}}
+\frac{c}{2}\,\frac{\mathcal R_Hf}{|x'|^{\frac{\alpha-2}{2}}\left(1-\left(\frac{|x'|}{R}\right)^c\right)}\right\|_{L^2(B_H(0,R))}^2
=\left\|\frac{\mathcal R_{2,H}f}{|x'|^{\frac{\alpha-4}{2}}}\right\|_{L^2(B_H(0,R))}^2 .
\end{multline}
\end{enumerate}
In particular, if $N+\alpha-4\neq0$ and $c\leq N-\alpha$, then
\[
\left(\frac{c\,(N+\alpha-4)}{4}\right)^2
\left\|\frac{f}{|x'|^{\frac\alpha2}\left(1-\left(\frac{|x'|}{R}\right)^c\right)}\right\|_{L^2(B_H(0,R))}^2
\leq\left\|\frac{\mathcal R_{2,H}f}{|x'|^{\frac{\alpha-4}{2}}}\right\|_{L^2(B_H(0,R))}^2,
\]
and if $3\leq\alpha\leq N-3c$, then
\[
\left(\frac{3c^2}{4}\right)^2
\left\|\frac{f}{|x'|^{\frac\alpha2}\left(1-\left(\frac{|x'|}{R}\right)^c\right)^{2}}\right\|_{L^2(B_H(0,R))}^2
\leq\left\|\frac{\mathcal R_{2,H}f}{|x'|^{\frac{\alpha-4}{2}}}\right\|_{L^2(B_H(0,R))}^2 .
\]
\end{thm}

\begin{proof}[Proof of Theorem~\ref{strat:unified}]
We apply $\int X_j(\cdot)\,dx=0$ to the functions
\[
\frac{x'_j\,|f|^2}{|x'|^{\alpha}\left(1-\left(\frac{|x'|}{R}\right)^c\right)},
\qquad
\frac{x'_j\,|f|^2}{|x'|^{\alpha}\left(1-\left(\frac{|x'|}{R}\right)^c\right)^{3}},
\qquad
\frac{x'_j\,|\mathcal R_Hf|^2}{|x'|^{\alpha-2}\left(1-\left(\frac{|x'|}{R}\right)^c\right)},
\]
which have compact support in $B_H(0,R)\setminus\{x'=0\}$, and sum over $j$. By
\eqref{prelim:horizontal-div}, we obtain the horizontal analogues of the three identities of
Lemma~\ref{Unified_Hardy} type used in the proof of Theorem~\ref{hom:unified}. Together with
\eqref{strat:P2} and $\mathcal R_H^2f=\mathcal R_{2,H}f-\frac{N-1}{|x'|}\mathcal R_Hf$, they give
the analogues of \eqref{hom:unified-square} and \eqref{hom:unified-split}. The argument of the
proof of Theorem~\ref{hom:unified}, with $Q$, $|x|$, $\mathcal R$, $\mathcal R_2$ replaced by
$N$, $|x'|$, $\mathcal R_H$, $\mathcal R_{2,H}$, then proves \eqref{strat:unified-I} and
\eqref{strat:unified-II}. The inequalities follow by dropping the nonnegative terms.
\end{proof}

\begin{rem}
When $\mathbb G$ is Abelian of step one, $N$ is the Euclidean dimension and $X_j=\partial_{x_j}$, and the stratified identities reduce to the radial Euclidean ones. For a general stratified group, $\mathcal R_H$ contains the horizontal left-invariant vector fields and therefore reflects the noncommutative group structure.
\end{rem}

\end{document}